\documentclass[11pt]{amsart}

\usepackage[a4paper,margin=1.15in]{geometry}
\usepackage{amsmath,amssymb,amsthm,mathtools,bbm}
\usepackage{enumitem}
\usepackage{microtype}
\usepackage[hidelinks]{hyperref}
\usepackage[nameinlink,noabbrev]{cleveref}
\usepackage{xcolor}

\newif\ifmarkchanges
\markchangestrue
\DeclareRobustCommand{\rev}[1]{{\ifmarkchanges\color{black}\fi#1}}

\numberwithin{equation}{section}
\makeatletter
\let\originalmaketag@@@\maketag@@@
\renewcommand{\maketag@@@}[1]{\originalmaketag@@@{\rev{#1}}}
\makeatother
\newtheorem{theorem}{Theorem}[section]
\newtheorem{lemma}[theorem]{Lemma}
\newtheorem{proposition}[theorem]{Proposition}
\newtheorem{corollary}[theorem]{Corollary}

\theoremstyle{definition}
\newtheorem{definition}[theorem]{Definition}
\newtheorem{remark}[theorem]{Remark}

\newcommand{\Pp}{\mathcal P}

\newcommand{\Qq}{\mathcal Q}
\newcommand{\eps}{\varepsilon}

\newcommand{\topent}{h_{\mathrm{top}}}

\newcommand{\diam}{\operatorname{diam}}
\newcommand{\supp}{\operatorname{supp}}

\newcommand{\hF}{\overline{F}}

\newcommand{\Dd}{\mathcal{D}}
\newcommand{\Gg}{\mathcal{G}}
\newcommand{\Uu}{\mathcal{U}}
\newcommand{\RR}{\mathcal{R}}
\newcommand{\mref}{\mathfrak{m}}

\definecolor{revisiongreen}{RGB}{0,110,45}

\title[\rev{Stadium MME via geometric methods}]{Bunimovich Stadium map: existence and uniqueness of MME via geometric methods}
\author{David Parmenter}
\date{December 2026}

\AtEndDocument{\bigskip{\footnotesize
  \noindent
  \textsc{D. Parmenter, School of Mathematics, University of Bristol, Bristol, BS8 1UG, UK, and the Heilbronn Institute for Mathematical Research, Bristol, UK.}
}}

\begin{document}

\begin{abstract}
    We prove the Bunimovich stadium map has a unique measure of maximal entropy. The proof of existence uses a geometric construction in the flavour of Parmenter-Pollicott. In particular defining a sequence of normalised reference measures on an unstable leaf and after taking averaged pushforward, any weak limits are measures of maximal entropy. For uniqueness, we work with the induced map and a Patterson-Sullivan type construction to obtain a family of reference measures on unstable manifolds which have the appropriate dynamical scaling and stable holonomy invariance. We show the unstable conditional measure of any induced ergodic MME coincides with this family of reference measures on almost every unstable leaf. 
\end{abstract}

\maketitle

\section{Introduction}

Measures of maximal entropy are those which best capture the orbit complexity of a dynamical system. For a map $F$, the basic questions are whether the supremum of $h_\nu(F)$ over invariant probability measures $\nu$ is attained, and whether the maximizing measure is unique. For transitive uniformly hyperbolic basic sets, these questions are part of the classical thermodynamic formalism of Sinai, Ruelle and Bowen. In particular, every H\"older continuous potential has a unique equilibrium state, and the zero potential gives the measure of maximal entropy~\rev{\cite{Bowen1975}}. Extending this picture to systems with nonuniform hyperbolicity and singularities requires additional control of the orbit segments on which the uniform theory breaks down.

The Bunimovich stadium is a fundamental example of this difficulty. Its boundary consists of two semicircles joined by parallel straight segments, and its chaotic behaviour arises from the defocusing mechanism despite the absence of dispersing boundary components. Bunimovich's work established strong ergodic properties for the natural invariant measure and made the stadium a central example in the theory of hyperbolic billiards \rev{\cite{Bunimovich1979}}. At the same time, trajectories can spend
arbitrarily long periods bouncing between the parallel sides or making nearly grazing collisions on a circular cap. These excursions, together with the singularities associated with grazing and changes of boundary curvature, make the original collision map nonuniformly hyperbolic. The detailed analysis of essential returns and invariant manifolds by Chernov and Zhang provides a geometric framework for treating these features \rev{\cite{ChernovZhang2007}}.

Much of the statistical theory of the stadium concerns its natural
smooth invariant measure. Markarian established polynomial decay
of correlations \rev{\cite{Markarian2004}}, while B\'alint and Gou\"ezel proved nonstandard limit laws that take into account the influence of the bouncing-ball trajectories \rev{\cite{BalintGouezel2006}}. 

Using geometric methods we answer the question on the existence and uniqueness of measure of maximal entropy for the Bunimovich stadium map.
\begin{theorem}
    There exists a unique measure of maximal entropy for the Bunimovich stadium map. 
    In particular the unique MME is the weak limit of the averaged pushforward of a sequence of reference measures supported on a piece of unstable manifold and absolutely continuous with respect to the volume on the leaf. 
\end{theorem}

A closely related development is the thermodynamic formalism of finite horizon Sinai billiards. Baladi and Demers proved existence and uniqueness of a measure of maximal entropy for finite-horizon Sinai billiard maps under a sparse recurrence condition near the singularities \rev{\cite{BaladiDemers2020}}. Their construction uses a transfer operator on a space of anisotropic distributions, and the resulting measure has full support and is Bernoulli. More recently, Climenhaga and Day removed the sparse recurrence condition and obtained existence and uniqueness for every
finite-horizon Sinai billiard map \rev{\cite{ClimenhagaDay2026}}. Their
construction uses Hausdorff measures on the associated one-sided
symbolic spaces. Carrand developed a complementary direct approach
through control of the entropy and pressure maps and the contribution of singularities \rev{\cite{Carrand2024}}. These results show how much of the classical maximal-entropy theory can survive the presence of billiard singularities. The stadium adds the problem of nonuniform expansion.

Our approach belongs to the programme of constructing equilibrium
states from measures on unstable manifolds. Climenhaga, Pesin and
Zelerowicz developed a geometric construction for transitive locally maximal hyperbolic sets using Carath\'eodory reference measures, and proved existence and uniqueness through their
scaling and holonomy properties \rev{\cite{ClimenhagaPesinZelerowicz2019}}. Parmenter and Pollicott introduced a construction based on modifying the densities of leaf volume and averaging its forward images, using unstable growth and entropy estimates  \rev{\cite{ParmenterPollicott2022}}. See also the analogous construction  for partially hyperbolic attractors in
\rev{\cite{ParmenterPollicott2026}}. These approaches connect the variational principle with the geometry of unstable manifolds. In the stadium, implementing that connection requires control of both the fragmentation of curves by singularities and their growth during long physical excursions. Additionally, \rev{\cite{parmenter-existence}} extends the unstable manifold methods to non-uniformly hyperbolic diffeomorphisms if one of two hypothesis hold. The first is an "SPR" type condition, a weakening of the condition in \rev{\cite{BuzziCrovisierSarig2025}} and the second is a "good/bad" orbit decomposition condition, analagous to \rev{\cite{ClimenhagaThompson2016}}. We explore methods analagous to the first condition.

The existence argument follows the general approach from \rev{\cite{parmenter-existence}}. In particular, using a sequence of invariant probability measures whose entropy approach the supremum. We show that the essential return set of \rev{\cite[\S2]{ChernovZhang2007}} has positive measure with respect to high entropy measures. 

There are additional difficulties here. In \rev{\cite{parmenter-existence}} there is a positive measure Pesin block to inherit unstable/stable manifolds at every point. Here we work with the unstable/stable manifolds of \rev{\cite{ChernovZhang2007}} and show that enough points have unstable/stable manifolds of a uniform scale. We show that there is an unstable manifold whose volume grows exponentially with the topological entropy
\begin{equation*}
    \limsup_{n\rightarrow \infty} \frac1n\log \sum_{I \subset F^nW^u(x)}\operatorname{Vol^u(I) = h_{top}(F)}
\end{equation*}
where $I$ are the connected intervals of $F^nW^u(x)$ which have been cut by the singularity curves. This uses similar counting estimates to \rev{\cite{BaladiDemers2020}}. In particular we use a branching lemma which shows that the intervals which always remain cut shorter than some $\delta$ do not contribute to the entropy. Using Misiurewicz type entropy bounds, we show that the averaged pushforwards of a sequence measures supported on $W^u(x)$ (equation \rev{\eqref{eq:reference-density}}) have a weak convergent subsequence which is a measure of maximal entropy.

The uniqueness argument extends this construction to a common family of reference measures on all unstable manifolds. Motivated by the Patterson-Sullivan construction \rev{\cite{Patterson1976,Sullivan1979}} of conformal measures and it's generalisation by Denker-Urba\'nski \rev{\cite{DenkerUrbanski1991}}, we apply an expontentially weighted summation procedure to the terminal measures in the existence proof. In particular, this gives a universal normalisation which produce conformal measures that can be compared along stable manifolds. The main additional estimates control the mass of short intervals and the mass discarded when singularity cuts interrupt these comparisons. After inducing on the essential section, we show that any induced MME on an unstable manifold must be equal to our constructed family on almost every leaf. Finally a geometric crossing result allows us to show that two MMEs must have the same basin and therefore the MME is unique.

\section{The stadium}

For $L>0$ and $R>0$, consider
\begin{equation*}
    Q = ([0,L] \times \{0\}) + \overline{B}_R(0) \subset \mathbb{R}^2.
\end{equation*}
This is the standard Bunimovich stadium with two parallel sides of length $L$ with semicircles connection their endpoints. There are four singularities where the curved faces meet the straight sides, denote these by
\begin{equation*}
    \mathcal{J} = \{(0,R),(0,-R),(L,R),(L,-R)\}.
\end{equation*}
At $q\in \partial Q$, the counterclockwise unit tangent $t(q)$ and inward unit normal $n(q)$ are continuous but the curvature jumps at the singularities.

A non-grazing outgoing unit velocity has the form
\begin{equation}
    v(q,\phi)=sin\phi t(q) + cos \phi n(q), \quad -\frac{\pi}{2} < \phi < \frac{\pi}{2}.
\end{equation}
The physical collision space is
\begin{equation}
    M^\mathrm{o} = \partial Q \times (-1,1).
\end{equation}
The singularity collision set is then
\begin{equation*}
    D^\mathrm{o} = \mathcal{J} \times (-1,1).
\end{equation*}
It is the union of four curves, each with fixed physical coordinate and the outgoing direction varies. Define the set of regular points whose orbits avoid the singularity collision set
\begin{equation*}
    M_{reg} = M^\mathrm{o} \setminus \bigcup_{k \in \mathbb{Z}} F^kD^{\mathrm{o}}.
\end{equation*}

\subsection{Compactification}

Set
\begin{equation*}
    \Phi(q,p) = (\sqrt{1-p^2}q_1, \sqrt{1-p^2} q_2, p), \quad q=(q_1,q_2) \in \partial Q, \quad -1\leq p \leq 1,
\end{equation*}
and let $\overline{M}$ be it's image. This is the standard two point compactification which at $p=1$ identifies the whole boundary to a single point $p_+$ and similarly for $p_-$. $\overline{M}$ is a compact topological space and let $\rho$ be the ambient Euclidean distance.

\begin{proposition}
\label{prop:compactification}
    The extension $\rev{\overline{F}(p_\pm) = p_\pm}$ is a homeomorphism of $\overline{M}$.
\end{proposition}

\rev{
\begin{proof}
The non-grazing stadium collision map is continuous on $M^{\mathrm{o}}$;
see \rev{\cite[\S2]{CincTroubetzkoy2023}}.
Time reversal, $\iota(q,p)=(q,-p)$, gives
$F^{-1}=\iota\circ F\circ\iota$, so $F$ is a homeomorphism there.
It remains to check continuity at the two added points.

Fix $\sigma\in\{-1,1\}$ and let $(q_j,p_j)\in M^{\mathrm{o}}$
with $p_j\to\sigma$. Write
$F(q_j,p_j)=(q'_j,p'_j)$.
After passing to a subsequence, compactness of $\partial Q$ gives
$q_j\to q$ and $q'_j\to q'$.
The outgoing velocities satisfy
\[
v_j=p_jt(q_j)+\sqrt{1-p_j^2}\,n(q_j)\longrightarrow\sigma t(q).
\]
If $q'=q$, continuity of the tangent gives $t(q')=t(q)$.
If $q'\ne q$, the limiting chord from $q$ to $q'$ has direction
$\sigma t(q)$ and lies in the supporting tangent line to the convex
stadium at $q$. Thus $q$ and $q'$ lie on the same flat supporting face
of $Q$, on which the oriented tangent is constant; again $t(q')=t(q)$.
Specular reflection preserves the tangential velocity component, hence
\[
p'_j=v_j\cdot t(q'_j)\longrightarrow\sigma.
\]
The same conclusion holds for every convergent subsequence of the
collision positions, so $p'_j\to\sigma$ for the original sequence.
Since $\partial Q$ is bounded, the definition of $\Phi$ now gives
$\Phi(q'_j,p'_j)\to p_\sigma$.
Consequently the extension fixing $p_+$ and $p_-$ is continuous.
It is also a bijection, because $F$ is a bijection of $M^{\mathrm{o}}$.
A continuous bijection from the compact space $\overline M$ to the
Hausdorff space $\overline M\subset\mathbb R^3$ is a homeomorphism.
\end{proof}}
There are a number of places where compactness leads to major simplification. For example, the variational principle in \textsection \rev{\ref{sec:entropy}} and subsequent counting bounds in Lemma \rev{\ref{lem:partition-count}}. Additionally, in deducing the existence and invariance of the weak limit of the unstable measures, $\mu_n$.

\subsection{The complete continuity partition}
\label{sec:partitions}

Write $D_e = \overline{\Phi({e} \times (-1,1))}$ for the compactified curve associated with $e \in \mathcal{J}$. Let $D = \bigcup_{e \in \mathcal{J}} D_e$ and $P_* = \{p_+,p_-\}$. Each $D_e$ is an embedded compact arc and it's endpoints are $p_+$ and $p_-$. Write
\begin{equation}
    S = D \cup \hF^{-1} D.
\end{equation}
Additionally, let
\begin{equation}
    \Pp = \{S, P_1 \dots, P_{16}\}
\end{equation}
where $P_i$ are the connected components of $\overline{M}\setminus S$. We'll call such partition elements, regular atoms. These agree with the generating partition of \rev{\cite{BackerChernov1998}} or \rev{\cite{CincTroubetzkoy2023}} and we will discuss the significance of this later. The partition records the current and future boundary components (along with the orientation in the later case). At times we will work with a partition that keeps track of past, current and future collisions. Call $\Pp^- := \hF \Pp = \{\hF A \text{ : } A \in \Pp$ and let 
\begin{equation*}
    \Qq = \Pp^- \vee \Pp.
\end{equation*}

For $n\geq1$, denote the refined partitions 
\begin{equation}
    \Pp^n = \bigvee_{k=0}^{n-1} \hF^{-k}\Pp \quad\quad \Qq^n = \bigvee_{k=0}^{n-1} \hF^{-k}\Qq = \Pp^- \vee \Pp^n = \hF\Pp^{n+1}.
\end{equation}
We see that $\Qq^n$ adds one previous label to the $n$ future labels of $\Pp$. Let $\mathcal{C}_n$ denote the set of non-empty regular atoms and $c_n = \# \mathcal{C}_n$.

\subsection{Essential collisions and the return map}

Label the open physical components $T_0,B_0,C_L,C_R$. For a regular point $x$, let $C_k(x)$ be the physical component at time $k$. Define
\begin{equation} \label{eq:essential-section}
    Y = \{x \in M_{reg} \text{ : } C_0(x) \in \{C_L,C_R\}, C_{-1}(x)\neq C_0(x) \text{ or } C_1(x) \neq C_0(x)\}.
\end{equation}
This is the same as the inducing set in \rev{\cite{ChernovZhang2007}}. By definition $Y$ contains the first and last collisions in a circular run.

On the points that return to $Y$, define the first return time and map resp. by
\begin{equation} \label{eq:first-return}
    \mathcal{R}(x) = \min\{n\geq 1 \text{ : } F^n(x) \in Y\} \quad\quad T(x) = F^{\mathcal{R}(x)}x.
\end{equation}

\subsection{Entropy}
\label{sec:entropy}


In each boundary chart, use arclength $s$ and angle $\phi$ and measure curve length with $ds^2 + d \phi^2$. The compactification  $\Psi(s,\phi) = \Phi(s,\sin\phi)$ is Lipschitz so there is some $C_{lip}$ such that
\begin{equation} \label{eq:metric-comparison}
    \diam_\rho V \leq C_{lip} |V|.
\end{equation}

On $(\overline{M},\rho)$ denote the dynamic Bowen metric $\rho_n(x,y)$ and let $s_n(r)$ be the largest cardinality of $(n,\epsilon)$ separated set of $\overline{M}$. Then define the topological entropy
\begin{equation*}
    h = h_{top}(\hF) = \lim_{r\rightarrow 0}\limsup_{n \rightarrow \infty} \frac{1}{n} \log s_n(r).
\end{equation*}

For a finite partition $\mathcal{A}$ and probability measure $\nu$, let 
\begin{equation*}
    H_\nu(\mathcal{A}) = - \sum_{A \in \mathcal{A}} \nu(A) \log \nu(A).
\end{equation*}
For invariant $\nu$ and generating $\mathcal{A}$, subadditivity gives
\begin{equation*}
    h_\mu(\hF) = \lim_{n \rightarrow \infty} \frac{1}{n} H_\nu(\mathcal{A}^n) = \inf_{n\geq 1} \frac{1}{n} H_\nu(\mathcal{A}^n).
\end{equation*}

The variational principle for compact systems \rev{\cite{Walters1982}} asserts that
\begin{equation*}
    h = \sup\{h_\nu(\hF) \text{ : } \nu \in \mathcal{M}_1(\overline{M})\}.
\end{equation*}

\section{Expanding and admissible curves}

As found in \rev{\cite{BackerChernov1998}} we define expanding curves and treat their restriction to regular cells. We will then show a geometric proposition about how expanding curves interact with the partition $\Pp$. 
Let $C$ be one of the four boundary components of the stadium. Let $q_C: I_C\rightarrow C$ be the arclength parametrisation. Then we can identify a coordinate $s$ in the interval $I_C$ instead of the physical coordinate. For example, $I_C = (0,L)$ on one of the straight sides.

\begin{definition}
    Consider a smooth graph, $W = \{(s,g(s)) \text{ : } s \in J\} \subset C \times \left(-\frac\pi2,\frac\pi2\right)$. It is called an open expanding curve if $J$ is an open interval and
    \begin{equation*}
        g'(s) > 0 \text{  on a straight-side chart}, \quad g'(s)<0 \text{  on circular-side chart}.
    \end{equation*}
    An admissible curve is an open expanding graph contained in one regular atom $P_i$. 
\end{definition}

\begin{proposition} \label{prop:curve-geometry}
    Let $\Pp$ be the partition as above.
    \begin{enumerate}
        \item Every subinterval of an admissible curve is admissible. Moreover, if $V$ is admissible and
        $
        I=V\cap\bigcap_{k=0}^{n} \hF^{-k}P_{i_k}
        $
        is nonempty, where all $P_{i_k}$ are regular partition atoms, then $F^nI$ is admissible.
        \item For every admissible $V$ and $A \in \mathcal{C}_{n+1}$, $V \cap A$ is empty or one open interval. The set $V \cap \bigcup_{k=0}^{n} \hF^{-k}S$ is finite and contains no nontrivial subinterval.
        \item Apart from a finite exceptional set, $\hF D$ is a finite union of admissible curves. In addition, $D \cap \hF^t(D)$ is finite for every $t \geq 1$.
    \end{enumerate}
    Every admissible curve and every $F^nI$ in (1) has length at most 
    \begin{equation} \label{eq:table-width}
        \mathsf L = \max\{L,\pi R\} + \pi.
    \end{equation}
\end{proposition}

\begin{proof}

By \rev{\cite{BackerChernov1998}}, the billiard map takes 
expanding curves to expanding curves on each regular branch, 
and the singularity curves in each boundary chart are 
contracting curves.

For each junction, the direction of the trajectory from a 
given point on a boundary component to that junction is 
uniquely determined, except when the trajectory is grazing. 
Consequently, each regular partition element is bounded in 
the collision-angle coordinate by consecutive contracting 
graphs or by the grazing boundaries. Since expanding and 
contracting curves have opposite monotonicity, an expanding 
curve intersects each singularity graph at most once. 
Therefore, for any expanding curve $W$,
\begin{equation}\label{eq:curve-one-step}
    W\cap S \text{ is finite}, \qquad
    W\cap P_i \text{ is empty or a single open interval}.
\end{equation}

We now prove (1) and (2) by induction. Let $V$ be an 
admissible curve and write
\[
    I_j=V\cap\bigcap_{k=0}^{j}\hF^{-k}P_{i_k}.
\]
For $j=0$, if $I_0$ is nonempty then $I_0=V$, and hence 
$I_0$ is admissible.

Suppose inductively that $I_j$ is a nonempty open interval, 
that $F^j|_{I_j}$ is smooth and injective, and that 
$F^jI_j$ is admissible. By the preservation of expanding 
curves, $F^{j+1}I_j$ is an expanding curve and
\[
    F^{j+1}I_{j+1}
    =F^{j+1}I_j\cap P_{i_{j+1}}.
\]
By \rev{\eqref{eq:curve-one-step}}, this intersection is either 
empty or a single open interval, and in the latter case 
it is admissible. Since $F^{j+1}|_{I_j}$ is smooth and 
injective, its preimage is a single open interval in $V$. 
Moreover, every open subinterval of an admissible curve 
is clearly admissible.

Finally, by \rev{\eqref{eq:curve-one-step}}, at each iteration 
only finitely many points are removed from each of the 
finitely many remaining intervals. Consequently,
\[
    V\cap\bigcup_{k=0}^{n}\hF^{-k}S
\]
is finite. This completes the proof of (1) and (2).

To prove (3), by \rev{\cite{BackerChernov1998}}, outside 
the junction set $D$, the set $\hF D$ consists of finitely 
many expanding curves. Moreover, $D\cap\hF D$ is finite, 
since there is at most one nongrazing trajectory connecting 
each ordered pair of junctions in one collision, and the 
compactification adds only two further points.

By \rev{\eqref{eq:curve-one-step}}, each of these expanding curves 
can be decomposed into finitely many admissible curves and 
finitely many points. Consequently, we can write
\[
    \hF D=E_1\cup\bigcup_{i=1}^{N_1}W_{1,i},
\]
where $E_1$ is a finite set of points and each $W_{1,i}$ 
is admissible.

Suppose inductively that
\[
    \hF^tD=E_t\cup\bigcup_{i=1}^{N_t}W_{t,i},
\]
where $E_t$ is finite and each $W_{t,i}$ is admissible. 
Since the image of an admissible curve is an expanding 
curve, applying $\hF$ and using \rev{\eqref{eq:curve-one-step}} 
gives a decomposition of the same form at time $t+1$.

Since admissible curves are disjoint from $D$, we have
\[
    D\cap\hF^tD\subseteq E_t.
\]
As $E_t$ is finite, it follows that $D\cap\hF^tD$ is finite 
for every $t\geq1$, completing the proof of (3).

    Finally, an expanding graph $g:J\to(-\pi/2,\pi/2)$ is monotone.
    On every compact subinterval $J'\subset J$,
    \[
        \int_{J'}\sqrt{1+g'(s)^2}\,ds
        \leq |J'|+\int_{J'}|g'(s)|\,ds
        \leq \ell_C+\pi.
    \]
    Exhausting $J$ by compact subintervals gives
    $|W|\leq\ell_C+\pi\leq L_*$. This applies to every admissible curve
    and, by (1), to every $F^nI$ in the statement.
\end{proof}

\section{Descendents and local branching}

Let $V$ be an admissible curve. For $n \geq 0$, define the $n$-descendants of $V$ to be the non-empty intersections of $V$ with the refinement of the non singular elements of $\Pp$:
\begin{equation*}
    I = V \cap \bigcap_{k=0}^n F^{-k}P_{i_k} \quad\quad i_k \in \{1,\dots,16\}.
\end{equation*}

Proposition \rev{\ref{prop:curve-geometry}} asserts that every such intersection is one open interval and $F^n$ is smooth and injective when restricted to each $I$. Denote the collection of descendants by $\Dd_n(V)$ and denote the cardinality and total length of the descendants by
\begin{equation*}
    b_n(V) = \#\Dd_n(V) \quad\quad Z_n(V) = \sum_{I\in\Dd_n(V)} |F^n(I)|.
\end{equation*}
Notice, $b_n$ is non decreasing as we remove only finitely many points when increasing $n$ to $n+1$. Additionally, we have the following trivial bounds,
\begin{equation} \label{eq:beta-gamma-bounds}
    1 \leq b_n(V) \leq 16^n \quad\quad 0 < Z_n(V) \leq \mathsf L b_n(V).
\end{equation}
For $I \in \Dd_n(V)$ and $0 \leq k \leq n$, let $I^{[k]} \in \Dd_k(V)$ be the unique parent containing $I$ and denote $V(I,k) = F^kI^{[k]}$ the image of this parent.

\subsection{Short admissible curves have linear intersections with singularity curves}

In this subsection we prove analogous statements of Chernov-Zhang \rev{\cite[\S9, (9.2)]{ChernovZhang2005}} for the induced map of the Bunimovich stadium and \rev{Baladi--Demers} \rev{\cite[\S5, (5.1)]{BaladiDemers2020}} for the finite horizon Sinai billiard, proving that the number of singularity curves meeting at a point is linearly bounded. We then conclude that sufficiently short admissible curves are cut into a linear number of descendants by singularity curves.

For $q\geq1$, let
\begin{equation*}
    K_q^\Pp = \sup_{x \in \overline{M}} \# \{A \in \Pp^q \text{ : } x \in cl(A)\}.
\end{equation*}
The number $K_q^\Pp$ counts the maximum number of possible histories near any point. Notice if $x$ is in the interior of a non-singularity partition element then it intersects exactly once and therefore the number above really counts the intersections with singularity curves meeting at a given point.

\begin{lemma} \label{lem:bounded-intersections}
    For the compactified stadium and the partition $\Pp$ defined in \textsection \rev{\ref{sec:partitions}} and $q\geq 1$, we have
    \begin{equation} \label{eq:k-q-bound}
        K_q \leq 16(q+1)+2.
    \end{equation}
\end{lemma}

\begin{proof}
    The cutting set,
    \begin{equation*}
        S_q = \bigcup_{k=0}^{q-1} \hF^{-k}S = \bigcup_{k=0}^{q} \hF^{-k}D.
    \end{equation*}
    Writing $D_1,\dots,D_4$ for the compact arcs at each of the four singularities and for $0\leq k\leq q$ and $i \in \{1,2,3,4\}$, denote 
    \begin{equation*}
        \Gamma_{i,k} = \hF^{-k}D_i.
    \end{equation*}
    Since $\hF$ is a homeomorphism, each $\Gamma_{i,k}$ is one compact embedded arc with endpoints in $P_*= \{p_-,p_+\}.$ Therefore, $S_q$ is the union of at most $4(q+1)$ such arcs.

    Additionally, by Proposition \rev{\ref{prop:curve-geometry}} the intersection $\hF^l(\Gamma_{i,k} \cap \Gamma_{j,l}) \subset \hF^{l-k}D \cap D$ ($k<l$) is finite outside of $P_*$ and therefore finite since $P_*$ consists of two points. Since $\hF$ is a bijection then we have show the intersection of two distinct arcs is finite and therefore not a non-trivial subarc. 

    Fix $x \in \overline{M}$. If $x$ lies in the interior of a $\Gamma_{i,k}$ then subdivide that arc at $x$. Then there is a disk around $x$, denoted $U_x$ (with radius depending on $x$ and $q$) such that there are no other points in the intersection of $S_q$. Locally therefore the singularity curves around $x$ look like the spokes of a wheel. Given each $\Gamma_{i,k}$ could contribute two spokes, there are at most $8(q+1)$ spokes around $x$. In addition, outside of these arcs the disk has been partitioned into $8(q+1)+1$ connected open sectors and the centre point. Therefore the total number of components in the partition is $16(q+1)+2$.


    Let $E$ be one of the partition elements of $U_x$. Lastly, we need to show that any $E \subset U_x$ is contained in an element $\Pp^q$. By construction, any element of the partition of $U_x$ was either fully contained in $S_q$ or disjoint from it. 
    Fix $k$. If $E$ lies on $\hF^{-k}S$ then any $\hF^ky \in E$ satisfies $\hF^ky \in S$. Else, $E$ is a connected subset of $U_x$. By construction, $\Pp \setminus S$ are the connected components of $\overline M \setminus S$ and so each $E \subset U_x$ is contained in a unique element of $\Pp$. Since this is independent of $k$ we have shown 
    \begin{equation*}
        \#\{A \in \Pp^q \text{ : } x \in cl(A)\} \leq 16(q+1)+2.
    \end{equation*}
    Taking supremum over all $x \in \overline M$ concludes the proof.
\end{proof}

\begin{lemma} \label{lem:incidence-of-short-curves}
    For each $q\geq1$, there is a $\delta_q>0$ such that for every admissible curve
    \begin{equation}
        |U| < \delta_q \quad \implies \quad b_q(U) \leq K_{q+1}^\Pp.
    \end{equation}
\end{lemma}

\begin{proof}
    Fix $q\geq1$. For $x\in \overline M$, let $O_x = \bigcap_{A \in \Pp^{q+1}:x\notin \overline{A}} \overline M \setminus cl(A)$. This is an open neighbourhood containing the partition elements whose closure contains $x$. Therefore, $O_x$ meets at most $K_{q+1}$ partition elements. 

    Choose a finite subcover of $\{O_x \text{ : } x \in \overline M\}$. Let $l_q$ be the Lebesgue number of this subcover. For any $0 < \delta_q < l_q/C_d$ (where $C_d$ is the constant from \rev{\eqref{eq:metric-comparison}}), 
    \begin{equation*}
        \diam(U) \leq C_d |U| < l_q.
    \end{equation*}
    Therefore, there is an $x$ in the subcover such that $U \subset O_x$. By Proposition \rev{\ref{prop:curve-geometry}} each $q$-descendant of $U$ contributes at most one interval and so $b_q(U) \leq K_{q+1}$.
\end{proof}

Notice, the bound on the number of elements of $\Pp^q$ alone is not enough. We had to rule out the behaviour using Proposition \ref{prop:curve-geometry} that $q$-descendant curves could repeatedly leave and re-enter a given element of $\Pp^q$.

We conclude this section with analogous results for the partiton $\Qq$. The result follows immediately from the following consequence of the definition, $\Qq^q = \hF \Pp \vee \Pp^q$.

\begin{corollary}
\label{cor:refined-counting}
    For $q\geq 1$, $K_q^Q = O(q)$. An admissible curve $U$ contained in a regular element of $\Qq$ meets each regular element of $\Qq^{q+1}$ in at most one interval. For a fixed $q\geq1$, there is a $\hat \delta > 0$ such that
        \begin{equation*}
        |U| < \hat\delta_q \quad \implies \quad \#\{A\in\Qq^{q+1} \text{ : } A \text{ regular, } U \cap A \neq \emptyset\}  \leq K_{q+1}^\Qq.
        \end{equation*}
\end{corollary}
We include the requirement that $A$ is regular here simply because it is the quantity we count later and it makes no difference to the bound.

\section{Entropy for \texorpdfstring{$\hF$}{F-bar}}

\begin{lemma}
\label{lem:boundary-mass}
    An ergodic invariant probability measure for $\hF$ that gives $D$ positive measure is supported in a periodic orbit.
\end{lemma}
\begin{proof}
    By Poincar\'e recurrence, a.e. point in $D$ returns to $D$ at some positive time. These returning points lie in the countable set 
    \begin{equation*}
        P_* \cup \bigcup_{t=1}^\infty (D \cap \hF^{-t}D).
    \end{equation*}
    Let $Z$ be the returning set. Then $\mu(Z) = \sum_{z \in Z} \mu(\{z\})$. As $Z$ is countable and positive measure there is a $z \in Z$ with $\mu(\{z\})>0$. By invariance each set $\{f^kz\}$ receives the same mass and therefore $z$ is periodic. By ergodicity, $\mu$ must be supported on that periodic orbit.
\end{proof}

An ergodic measure with positive entropy therefore gives $D$, $S$, and their full orbit saturations measure zero. It also gives the bouncing family measure zero, since $F^2$ is the identity there. On the remaining regular trajectories the connected partition $\Pp$ is generating \rev{\cite{BackerChernov1998}}, with the bouncing exception discussed in \rev{\cite{CincTroubetzkoy2023}}.

Consequently, for every positive-entropy ergodic $\nu$,
\begin{equation}\label{eq:generator-entropy}
 h_\nu(\hF)=h_\nu(\hF,\Pp)\le\log |\Pp|.
\end{equation}
Ergodic decomposition gives the same upper bound for all invariant probabilities. The natural stadium invariant measure has positive entropy by the classical hyperbolic theory \rev{\cite{Bunimovich1979}}; see also the introductory discussion in \rev{\cite{CincTroubetzkoy2023}}. The variational principle therefore gives
\begin{equation}\label{eq:h-finite}
 0<h\le\log |\Pp|<\infty.
\end{equation}

\subsection{Entropy and \texorpdfstring{$\Qq$}{Q}}

Let $N_n = \#\{A \in \Qq^n \text{ : } A \neq \emptyset\}$ be the number of non empty elements in the refined partition. The next lemma proves that this grows exponentially like the entropy.

\begin{lemma}
\label{lem:partition-count}
    \begin{equation*}
        \lim_{n \rightarrow \infty} \frac{1}{n}\log N_n = h.
    \end{equation*}
\end{lemma}

\begin{proof}
    Fix $q\geq 1$. For each $x$ choose an open neighbourhood $O_x$ as in the proof of \rev{Lemma} \rev{\ref{lem:incidence-of-short-curves}}. It meets at most $K_q^\Qq$ atoms. Again take the Lebesgue number $d_q>0$ of the finite subcover. 

    Choose an $(n,d_q/3)$-spanning set for $\overline M$. Fix a Bowen ball $B$ around a spanning point, it has diameter at most $2d_q/3$. Splitting $n$ into blocks if length $q$. Every length $q$ block of the orbit of $B$ meets at most $K_q^\Qq$ atoms. The final incomplete block $r = n - mq<q$ for some $m\in\mathbb{N}$ can meet at most $|\Qq|^r$ atoms. Therefore,
    \begin{equation*}
        N_n \leq r_n(\overline M, d_q/3) (K_q^\Qq)^{m} |\Qq|^r.
    \end{equation*}
    Take $\log$s and divide by $n$. Take the $\limsup$ as $n$ and $q$ tend to infinity and use the fact that $\log(K_q^\Qq)/q \rightarrow 0$ to conclude the upper bound. 

    To show the lower bound we use the variational principle. If $\nu$ is ergodic and $\Qq$ a generating partition then
    \begin{equation*}
        h_\nu(F) = h_\nu(F,\Qq) \leq \frac{1}{n}H_\nu(\Qq^n) \leq \frac{1}{n}\log N_n.
    \end{equation*}
    Taking supremum concludes the lower bound.
\end{proof}

\section{Unstable manifolds} \label{sec:unstable-manifolds}

In this section we'll state a collection of results from \rev{\cite[\S5]{ChernovZhang2007}} about the existence of stable/unstable manifolds as limits of refinements of $\Qq$.

\begin{proposition}
\label{prop:past-future-fibres}
    Let $x \in Y$ be a regular point with infinitely many essential returns (in the relevant direction). 

    The set of points with the same $\Qq$ past as $x$,
    \begin{equation*}
        \xi^u(x) = \bigcap_{k\geq 0} \hF^k \Qq(\hF^{-k}x) 
    \end{equation*}
    has a completion $I^u(x)$ which is a compact interval (possibly degenerate). If $I^u(x)$ is non-degenerate then it's interior is a genuine local unstable manifold.

    The set of points with the same $\Qq$ future as $x$,
    \begin{equation*}
        \xi^s(x) = \bigcap_{k\geq 0} \hF^{-k} \Qq(\hF^{k}x) 
    \end{equation*}
    has a completion $I^s(x)$ which is a compact interval (possibly degenerate). If $I^s(x)$ is non-degenerate then it's interior is a genuine local stable manifold.
\end{proposition}

\subsection{Radii of unstable manifolds}

Write $Y_\infty^u$ for the points in Y which have infinite negative essential returns and analogously write $Y_\infty^s$ for infinite positive essential returns. Let $Y_\infty = Y_\infty^u \cap Y_\infty^s$. 

For $\nu \in \mathcal{M}_1(\overline M)$ with $\nu(Y)>0$, recurrence gives $\nu(Y \setminus Y_\infty) = 0$.

When $x$ is in the interior of $I^u$ (or interior of $I^s$ resp.), denote
\begin{equation*}
    r^u(x) = dist_{I^u(x)}(x, \partial I^u(x)), \quad\quad r^s(x) = dist_{I^s(x)}(x, \partial I^s(x)),
\end{equation*}
with the convention that these are zero if $I^{s/u}(x)$ is a singleton or if $x \in \partial I^{s/u}$.

\section{Conditional probability and the entropy identity}

Let $\nu$ be ergodic invariant probability measure with positive entropy. Write its disintegration over $\xi^u$ as
\[
 \nu=\int\nu_C\,d\widehat\nu(C).
\]
The probability $\nu_C$ describes the distribution along a fixed past atom. It is not arclength and need not have a density with respect to arclength.

Define the partition
\begin{equation}
 \mathcal{F}^q=\bigvee_{k=1}^{q}\hF^{-k}\Qq
\end{equation}
which records the next $q$ labels. Since $\Qq$ is a finite generator for $\nu$, the chain rule and invariance give
\begin{equation}\label{eq:conditional-rate}
 H_\nu(\mathcal{F}^q \mid\xi^u)=q h_\nu(\hF).
\end{equation}
To see the indexing, write $X_k$ for the $\Qq$-label at time $k$. Then
\[
\begin{split}
 H(X_1,\ldots,X_q\mid X_0,X_{-1},\ldots)
 &=\sum_{k=1}^q H(X_k\mid X_{k-1},X_{k-2},\ldots)\\
 &=q h_\nu(F,\Qq).
\end{split}
\]
This is standard, for example see \rev{\cite{Walters1982}}.

\rev{
By the conditional Shannon-McMillan-Breiman Theorem, for almost every $C$ and $\nu_C$-almost every $x$,}
\begin{equation*}
 -\frac1q\log\nu_C(\mathcal F_q(x))\rightarrow h_\nu(F)>0.
\end{equation*}

\subsection{Count the histories available near an endpoint}
Fix $q$. Choose $0<\delta<\hat\delta_q/2$, where $\hat\delta_q$ is given in Corollary \rev{\ref{cor:refined-counting}}. \textcolor{black}{Therefore, the (at most) two intervals of length $\leq\delta$ at the endpoints of $I^u(x)$ satisfy the bound in Corollary \rev{\ref{cor:refined-counting}}}.

We use this estimate only on fibres based in $Y$. Since $Y$ agrees modulo $\nu$ with the union $Y_0$ of regular $\Qq$-atoms, it is constant modulo conditional null sets on almost every past fibre. Fibres outside $Y$ will be placed entirely in the unrestricted part of the following calculation.

\begin{proposition}\label{prop:low-measure-small-manifolds}
For every $\eps>0$, there are $\delta>0$ and $h_0<h$, independent of $\nu$, such that every ergodic invariant probability with $h_\nu(\overline{F})>h_0$ satisfies
\begin{equation*}
 \nu\{x\in Y:r^u(x)<\delta\}<\eps,
 \qquad
 \nu\{x\in Y:r^s(x)<\delta\}<\eps.
\end{equation*}
\end{proposition}
\begin{proof}
Let $E_\delta^u=\{x\in Y:r^u(x)<\delta\}$. For a past atom $C$, set $p_C=\nu_C(E_\delta^u)$. First condition on whether a point is in $E_\delta^u$. This is binary and has entropy
\begin{equation*}
 H_2(p_C)=-p_C\log p_C-(1-p_C)\log(1-p_C).
\end{equation*}

If $x \in E_\delta^u(x)$ there are at most $B_q = 2K_{q+1}^\Qq + 2$ possible future names. Otherwise there are at most $A_q = N_{q+1}$. Since $\lim_{q \rightarrow \infty} \log B_q/q = 0$ and $\lim_{q \rightarrow \infty} \log A_q/q = h$ then for $q$ large enough, $A_q > B_q$. The entropy chain rule gives
\begin{equation*}
 H_{\nu_C}(\mathcal{F}^q)
 \le H_2(p_C)+p_C\log B_q+(1-p_C)\log A_q.
\end{equation*}
The formula remains valid for $p_C=0$ or $1$, with $0\log0=0$.

Put $p=\nu(E_\delta^u)=\int p_C\,d\widehat\nu(C)$. Integrating the preceding inequality, using $H_2(p_C)\le\log2$ and \rev{\eqref{eq:conditional-rate}}, gives
\begin{equation}\label{eq:endpoint-key}
 qh_\nu(\hF)\le\log2+p\log B_q+(1-p)\log A_q.
\end{equation}
For $q$ large enough that $A_q>B_q$, rearrange:
\begin{equation}\label{eq:endpoint-ratio}
 p\le
 \frac{\log A_q-qh_\nu(F)+\log2}
      {\log A_q-\log B_q}.
\end{equation}
This inequality gives a uniform estimate because $A_q$, $B_q$, and $\delta$ have been chosen without knowing $\nu$.

Choose $\eta>0$ such that
\begin{equation*}
 \eta<h/4,\qquad \frac{3\eta}{h-2\eta}<\eps.
\end{equation*}
Choose $q$ sufficiently large satisfying
\begin{equation*}
 h-\eta\le\frac{\log A_q}{q}\le h+\eta,
 \qquad\frac{\log B_q}{q}\le\eta,
 \qquad\frac{\log2}{q}\le\eta.
\end{equation*}
Choose the corresponding $\delta$ and set $h_0=h-\eta$. If $h_\nu(F)>h_0$, the numerator in \rev{\eqref{eq:endpoint-ratio}}, divided by $q$, is less than $3\eta$. Its denominator, divided by $q$, is at least $h-2\eta$ and therefore $p<\eps$.

Apply the same argument to $\hF^{-1}$ and the future partition. Take the smaller of the two radii and the larger of the two entropy thresholds.
\end{proof}



\section{Positive entropy forces visits to the essential section}

On the original sixteen regular two-collision labels, six describe a neutral run,
\begin{equation*}
 T_0B_0,\quad B_0T_0,\quad
 C_LC_L^+,\quad C_LC_L^-,\quad
 C_RC_R^+,\quad C_RC_R^-.
\end{equation*}

We will show that infrequent visits to $Y$ force the entropy to be small, since neutral runs have a deterministic continuation until a change of run occurs. Consequently, measures with entropy bounded away from zero must give uniformly positive mass to $Y$.

We say a collision and successor follows the rule if
\begin{equation*}
\begin{aligned}
C_LC_L^\pm &\mapsto C_LC_L^\pm,\\
C_RC_R^\pm &\mapsto C_RC_R^\pm,\\
T_0B_0 &\mapsto B_0T_0,\\
B_0T_0 &\mapsto T_0B_0.
\end{aligned}
\end{equation*}
Else we say the successor deviates.

If none of $x,Fx,F^2x$ are essential then we show the prescribed successor rule is followed. Consider the options for $Fx$. If $C_0(Fx)$ is a circular side then by definition of $Fx$ being non essential then $C_0(x)$ and $C_0(F^2x)$ must also be the same circular side and with the same direction. Otherwise if $C_0(Fx)$ is a straight side, again by definition of $Y$, $x$ and $F^2x$ must collide with the opposing straight face. Then if $x$ deviates from the successor rule
\begin{equation*}
    x \in Y \cup F^{-1}Y \cup F^{-2}Y.
\end{equation*}

Let $X_0,X_1$ be consecutive $\Pp$ labels and $Z$ a variable that is zero if $X_0X_1$ follows the successor rule and one otherwise. Additionally, let $p$ be the probability that $Z=1$. Using the generating property of $\Pp$ and standard entropy identities
\begin{equation}\label{eq:deviation}
\begin{aligned}
    h_\nu(F) 
        & \leq H_\nu(Z \mid X_0) + H_\nu(X_1 \mid X_0, Z) \\
        & \leq H_\nu(Z) + (1-p)H_\nu(X_1\mid X_0, Z=0) + pH_\nu(X_1\mid X_0, Z=1) \\
        & \leq H_2(p) + p \log |\Pp|. 
\end{aligned}
\end{equation}
We use that $X_0$ and $X_1$ following the successor rule determines the next collision.
With this entropy bound we are able to prove the following Lemma.

\begin{lemma}[Uniform essential mass]\label[lemma]{lem:essential-mass}
For every fixed $h_*>0$, there is $b>0$ such that
\begin{equation}
 h_\nu(F)\geq h_*\quad\Longrightarrow\quad\nu(Y)\ge b
\end{equation}
for every regular ergodic invariant probability.
\end{lemma}
\begin{proof}
The function $\phi(t)=H_2(t)+t\log |\Pp|$ is continuous and $\phi(0)=0$. Choose $t_*>0$ so that $\sup_{0\le t\le t_*}\phi(t)<h_*$. If $\nu(Y)<t_*/3$, then $p<t_*$ and \rev{\eqref{eq:deviation}} contradicts $h_\nu(F)\ge h_*$. Take $b=t_*/3$.
\end{proof}

Set $h_*=h/2$ and fix the resulting $b$. Choose $\eps<b/8$ in \rev{Proposition \ref{prop:low-measure-small-manifolds}}. After choosing its radius $\delta_*$, put $\delta=\delta_*/4$. Then
\begin{equation}\label{eq:gdelta}
 G=G_\delta=\{x\in Y_\infty:r^u(x)\ge4\delta,\ r^s(x)\ge4\delta\}
\end{equation}
has
\begin{equation}\label{eq:gmass}
 \nu(G_\delta)\ge b-2\eps>3b/4
\end{equation}
for every sufficiently high-entropy ergodic $\nu$. Recurrence justifies the restriction to $Y_\infty$ without changing the bound. Fix $\tau_0=b/2$. Then $\nu(G)\ge\tau_0$ for every measure above the chosen entropy threshold.

\subsection{Local product structure}
\label{subsec:local-product}

Now that we are equipped with a set of points with uniform scale of unstable/stable manifolds we can again use Chernov-Zhang \rev{\cite{ChernovZhang2007}} to deduce a local product structure.

\begin{lemma} \label{lem:lps}
    For every $\delta>0$, there is a $\tau>0$ such that whenever $x,y \in G_\delta$ belong to the same regular $\Qq$ element and $d(x,y)<\tau$, their local stable and unstable manifolds intersect at a unique interior point
    \begin{equation*}
        W_{loc}^u(x) \cap W_{loc}^s(y) \neq \emptyset.
    \end{equation*}
\end{lemma}

This is a direct consequence of \rev{\cite{ChernovZhang2007}}, that within each regular $\Qq$ element stable/unstable manifolds have uniformly bounded slopes and are uniformly transversal. This along with the uniform radii in $G_\delta$ is enough for the proof.


For each regular element $Q\in\Qq$, choose a maximal
$\tau/2$-separated subset of $G_\delta\cap Q$.
Let $\{x_i\}_{i=1}^m$ denote the union of these sets. By maximality, for every $y\in G_\delta$ there exists an $x_i$ in the same $\Qq$-element such that
$d(x_i,y)\leq\tau/2$. For each $i \in \{1,\dots,m\}$, let $W_i = W_{2\delta}^u(x_i)$.

\begin{proposition} \label{prop:dense-unstable}
    For every $y \in G_\delta$, some $W_i$ intersects $W_{\delta}^s(y)$ at some point $\pi_i(y)$. Then
    \begin{equation*}
        \pi_i(y) \in \Qq^n(y) \quad \quad \text{for every $n\geq 1$}.
    \end{equation*}
    Consequently, any element of $\Qq$ intersecting $G_\delta$ also intersects at least one of the $W_i$.
\end{proposition}

The proof follows from the construction of $W_i$ and Lemma \rev{\ref{lem:lps}} along with the observation that by construction stable manifolds respect the partition $\Qq^n$.


\section{Concluding unstable manifold growth}
\label{sec:unstable-growth}

This section concludes the proof of the exponential growth rate of a specially chosen unstable manifold is at least the topological entropy.

\begin{theorem} \label{thm:unstable-growth}
    There is a local unstable manifold $W$ such that growth of $\hF^n W$ (cut by the singularity curves) is exponential with the topological entropy
    \begin{equation*}
        \limsup_{n \rightarrow \infty} \frac1n \log\sum_{I\in\Dd_n(W)}|\hF^n(I)| \geq h_{top}(f).
    \end{equation*}
\end{theorem}

The reverse inequality is shown by the variational principle in \textsection \rev{\ref{sec:existence-of-mme}}. This is the backwards time analogous result of Baladi-Demers \rev{\cite{BaladiDemers2020}}.

\begin{proof}
Let $\nu_j$ be ergodic invariant probability measures with
\begin{equation}
   h_{\nu_j}(\hF)\longrightarrow h.  
\end{equation}

For large $j$, \eqref{eq:gmass} supplies the measurable set $G_\delta$ and positive mass bound $\tau_0>0$. 
The finite family in Proposition \ref{prop:dense-unstable} was chosen from this set and is independent of $j$.

Fix $j$ and $\eps>0$. Fix $\delta$ small and let $\tau_0$ be the lower bound given by equation \rev{\eqref{eq:gmass}}. The conditional Shannon--McMillan--Breiman (and Egorov's) theorem for $\Qq$ gives the following; there is an $N\in\mathbb{N}$ such that for all $n>N$, and a set $E_{j,n}\subset G$ of measure at least $\tau_0/2$ such that
\begin{equation}\label{eq:smb-bound}
 \nu_j(\Qq^n(x))\le e^{-n(h_{\nu_j}(F)-\eps)}
 \quad(x\in E_{j,n}).
\end{equation}

Let $\mathcal H_{j,n}$ be the regular $\Qq^n$-atoms meeting $E_{j,n}$. Each has measure bounded by the right side of equation \rev{\eqref{eq:smb-bound}}, so
\begin{equation}\label{eq:cell-lower}
 \#\mathcal H_{j,n}\ge
 \frac{\tau_0}{2}e^{n(h_{\nu_j}(F)-\eps)}.
\end{equation}

By Proposition \rev{\ref{prop:dense-unstable}}, each of those atoms meets at least one fixed $W_i$. By definition, $\Qq^n=\Pp^-\vee\Pp^n$, and the $\Pp^-$-label is already fixed on $W_i\subset\xi^u(x_i)$. Therefore, two different $\Qq^n$-atoms meeting this same $W_i$ have different $\Pp^n$-labels. Each nonempty intersection is one open $(n-1)$-descendant by Proposition \rev{\ref{prop:curve-geometry}}; its intersection point lies inside the regular atom, not just at an endpoint. Thus
\begin{equation}\label{eq:sum-b}
 \sum_{i=1}^m b_{n-1}(W_i)
 \ge\frac{\tau_0}{2}e^{n(h_{\nu_j}(F)-\eps)}.
\end{equation}

Define
\begin{equation*}
 \beta(W_i)=\limsup_{n\to\infty}\frac1n\log b_n(W_i).
\end{equation*}
A finite sum has exponential limsup rate equal to the largest of it's terms. Equation \rev{\eqref{eq:sum-b}} gives
\begin{equation*}
 \max_i\beta(W_i)\ge h_{\nu_j}(F)-\eps. 
\end{equation*}
Let $\eps\rightarrow0$, then $j\to\infty$. The curves did not change with $j$, so
\begin{equation}\label{eq:fixed-leaf}
 \max_{1\le i\le m}\beta(W_i)\ge h.
\end{equation}
Choose one index attaining this finite maximum and denote its curve by $W$. We have selected one genuine unstable interval which has a full entropy number of descendants. We need to link this back to the arclength to finish the proof. We use the idea from \rev{\cite{BaladiDemers2020}} to chop $F^nW$ into smaller pieces by the singularities and show the pieces that always stay very small have subexponential growth. We have shown all the pieces and now we put them together.

\begin{definition}\label[definition]{def:ungrowing}
Fix $\delta>0$. For $k\ge1$, define
\[
 \Gg_k^\delta(V)=\{J\in\Dd_k(V):|F^kJ|\ge\delta\},
 \qquad g_k(V;\delta)=\#\Gg_k^\delta(V).
\]
For $n\ge1$, define the ungrowing descendants
\begin{equation}\label{eq:ungrowing}
 \Uu_n^\delta(V)=
 \{I\in\Dd_n(V):|V(I,k)|<\delta\text{ for every }1\le k<n\},
\end{equation}
where $V(I,k) = \hF^k I^{[k]}$ and write $u_n(V;\delta)=\#\Uu_n^\delta(V)$, with $u_0(V;\delta)=1$.
\end{definition}

The initial and final times are excluded from \rev{\eqref{eq:ungrowing}}. In particular, $\Uu_1^\delta(V)=\Dd_1(V)$, and an ungrowing descendant may have a long final image. These conventions simplify the decomposition and have no effect on exponential rates.

The lengths tested here are $|F^kI^{[k]}|$, not $|F^kI|$. The parent $I^{[k]}$ is the whole interval present before later cuts are imposed. A small final interval could have come from a long earlier parent; such an interval must not be classified as having remained short merely because later restrictions made it small.

\begin{lemma} \label{lem:slow}
For every $\alpha>0$, there are $\delta>0$ and $C_\alpha<\infty$ such that
\begin{equation}\label{eq:slow}
 u_n(V;\delta)\le C_\alpha e^{\alpha n}
 \qquad(n\ge0)
\end{equation}
for every admissible $V$.
\end{lemma}
\begin{proof}[Proof of Lemma \ref{lem:slow}]
Put $B_q=\max\{1,K_{q+1}\}$. By Lemma \rev{\ref{lem:bounded-intersections}}, choose $q$ so large that
\begin{equation*}
 \frac{\log B_q}{q}<\alpha.
\end{equation*}
Fix $\delta\le\delta_q$ from Lemma \rev{\ref{lem:incidence-of-short-curves}}.

Any initial admissible curve has at most $|\Pp|$ first-step descendants. Along an ungrowing $n$-descendant, the maximal-prefix image at every time $1\le k<n$ is shorter than $\delta$.

Starting at time $1$, group the remaining iterations into blocks of length $q$. At each full-block start the relevant image is short, so it has at most $B_q$ next-block descendants. A final incomplete block has at most $|\Pp|^q$ possibilities. 
For $n\ge2$,
\begin{equation}
 u_n(V;\delta)
 \le |\Pp|^{q+1}B_q^{\lfloor(n-1)/q\rfloor}
 \le |\Pp|^{q+1}e^{\alpha n}.
\end{equation}
Increase the constant if needed to include $n=0,1$.
\end{proof}


We can now decompose $b_n$ by looking at the time when the growing descendants become ungrowing.

\begin{lemma}\label{lem:last-long}
For every $n\ge1$,
\begin{equation}\label{eq:last-long}
 b_n(V) = u_n(V;\delta)+
 \sum_{k=1}^{n-1}\ \sum_{J\in\Gg_k^\delta(V)}
 u_{n-k}(F^kJ;\delta).
\end{equation}
\end{lemma}
\begin{proof}[Proof of Lemma \ref{lem:last-long}]
Count $I\in\Uu_n^\delta(V)$ in the first term. Otherwise a proper positive-time prefix is long. Let $k\in\{1,\ldots,n-1\}$ be the last time at which its maximal-prefix image is long, and set $J=I^{[k]}$. The continuation $F^kI$ is an $(n-k)$-descendant of $F^kJ$. All images $F^{k+i}I$ ($k+i<n$) are short by maximality of $k$ and thus belong to $\Uu_{n-k}^\delta(F^kJ)$.
\end{proof}

Every good $k$-descendant has terminal length at least $\delta$. Therefore
\begin{equation}\label{eq:good-count}
 \delta\,g_k(V;\delta)
 \le\sum_{J\in\Gg_k^\delta(V)}|F^kJ|
 \le Z_k(V).
\end{equation}

\begin{proposition}\label{prop:renewal}
For the constants in Lemma \ref{lem:slow},
\begin{equation}\label{eq:renewal}
 b_n(V)\le C_\alpha e^{\alpha n}
 +\frac{C_\alpha}{\delta}
   \sum_{k=1}^{n-1}Z_k(V)e^{\alpha(n-k)}.
\end{equation}
\end{proposition}
\begin{proof}[Proof of Proposition \ref{prop:renewal}]
Apply Lemma \ref{lem:slow} to each admissible terminal curve $F^kJ$ in \rev{\eqref{eq:last-long}}, and then use \rev{\eqref{eq:good-count}}.
\end{proof}

Equation \rev{\eqref{eq:renewal}} says that branch complexity comes either from an entirely ungrowing history or from some earlier production of length, followed by low-complexity short fragmentation. This is the central estimate of the growth-first argument.


Define
\begin{equation}\label{eq:rates}
 \beta(V)=\limsup_{n\to\infty}\frac1n\log b_n(V),
 \qquad
 \gamma(V)=\limsup_{n\to\infty}\frac1n\log Z_n(V).
\end{equation}
From \rev{\eqref{eq:beta-gamma-bounds}}, $0\le\beta(V)\le\log a$ and $\gamma(V)\le\beta(V)$.

\begin{proposition}\label{prop:rates}
If $\beta(V)>0$, then $\gamma(V)=\beta(V)$.
\end{proposition}
\begin{proof}[Proof of Proposition \ref{prop:rates}]
Fix $0 < \alpha < \beta$ and use \rev{\eqref{eq:renewal}}. 
By definition, for any $t>\gamma(V)$, 
and $\eps>0$ there is $C_\eps$ such that
\begin{equation*}
 Z_k(V)\le C_\eps e^{k(t+\eps)}\qquad(k\ge1).
\end{equation*}
Hence
\begin{equation*}
 \sum_{k=1}^{n-1}Z_k(V)e^{\alpha(n-k)}
 \le C_\eps n e^{n\max\{\alpha,t+\eps\}}.
\end{equation*}
Taking exponential rates and then $\eps\rightarrow0$ gives
\begin{equation}\label{eq:rate-max}
 \beta(V)\le\max\{\alpha,t\}.
\end{equation}
Therefore, by our choice of $\alpha<\beta(V)$, $\beta(V) \leq t$. Since this holds for any $t > \gamma(V)$ then $\beta(V) \leq \gamma(V)$.
\end{proof}

We now complete the proof of Theorem \rev{\ref{thm:unstable-growth}}. Using Proposition \ref{prop:rates} and the particular choice of $W$
\begin{equation*}
    \gamma(W)=\beta(W)\ge h_{top}(f) >0.
\end{equation*}
\end{proof}




\section{Existence of MME} \label{sec:existence-of-mme}

Now that we know the growth of the unstable manifold, we can prove existence of an MME. Initially we show this for the compactified system and conclude for the original billiard. The proof is analogous to the Misiurewicz construction used in \rev{\cite{ParmenterPollicott2022}}.

For the maximal unstable interval $W$ from Theorem \rev{\ref{thm:unstable-growth}}, let $Z_n=Z_n(W)$. Let $m_W$ be the arclength. On a regular descendant $I\in\Dd_n(W)$, let $J_IF^n$ be the positive arclength Jacobian. Define
\begin{equation}\label{eq:reference-density}
 \lambda_n(A)=\frac1{Z_n}
 \sum_{I\in\Dd_n(W)}\int_{A\cap I}J_IF^n(x)\,dm_W(x).
\end{equation}
 Since $Z_n$ is the normalising constant, $\lambda_n$ is a sequence of probability measures and gives the finitely many excluded cutting points mass zero. The one-dimensional change-of-variables formula gives
\begin{equation*}
 \lambda_n(A)=\frac1{Z_n}
 \sum_{I\in\Dd_n(W)}|F^n(A\cap I)|.
\end{equation*}
Since $F$ is injective, regular terminal images are disjoint.

Choose a sequence $n_j\to\infty$ such that
\[
\lim_{j\to\infty}\frac{1}{n_j}\log Z_{n_j}(W)
=\gamma(W)\geq h.
\]
By compactness, passing to a subsequence if necessary,
the measures
\[
\mu_j=\frac{1}{n_j}\sum_{k=0}^{n_j-1}
(\overline F^k)_*\lambda_{n_j}
\]
converge weakly to a probability measure $\mu$.
By the usual telescoping argument, $\mu$ is
$\overline F$-invariant.

For $A\in\Pp^{n+1}$, put
\begin{equation}
 L_{n,A}=\sum_{I\in\Dd_n(W)}|F^n(A\cap I)|.
\end{equation}


Fix $\varepsilon>0$. By \rev{Lemma} \rev{\ref{lem:bounded-intersections}}, choose $q\geq 1$ sufficiently large such that
\[
\frac{\log K_q}{q}<\varepsilon.
\]

By the construction in the proof of Lemma \rev{\ref{lem:incidence-of-short-curves}}, there
exists a finite open cover of $\overline M$ such that each
element of the cover intersects at most $K_q$ atoms
of $\mathcal P^q$. Additionally, we may choose a finite measurable partition $\eta$
subordinate to this cover such that
$\mu(\partial\eta)=0$.

For each $n\geq 1$, write
\begin{equation*}
\eta^n=\bigvee_{k=0}^{n-1}\overline F^{-k}\eta.
\end{equation*}

Let $A\in\eta^n$. Dividing the orbit segment into
blocks of length $q$, we see that $A$ intersects at
most
\[
K_q^{\lfloor n/q\rfloor}|\mathcal P|^q
\]
atoms of $\mathcal P^{n+1}$.

By Proposition \rev{\ref{prop:curve-geometry}}, each regular atom of
$\mathcal P^{n+1}$ intersects $W$ in at most one
descendant interval, whose terminal image has
length bounded above by a uniform constant $L_0$.
Consequently,
\begin{equation*}
L_{n,A} \leq |F^n(A\cap W)|
\leq L_0 K_q^{\lfloor n/q\rfloor}|\mathcal P|^q
\leq C_q e^{n\varepsilon},
\end{equation*}
where $C_q=L_0|\mathcal P|^q$ is independent of $n$.



Hence
\begin{align*}
H_{\lambda_n}(\eta^n)
&=-\sum_{A\in\eta^n}\lambda_n(A)
                    \log\lambda_n(A)\\
&=\log Z_n(W)-
 \sum_{A\in\eta^{n}}\frac{L_{n,A}}{Z_n(W)}\log L_{n,A} \\          
&\geq \log Z_n(W)-n\varepsilon-\log C_q.
\end{align*}

In particular,
\[
\liminf_{j\to\infty}
\frac{1}{n_j}H_{\lambda_{n_j}}(\eta^{n_j})
\geq \gamma(W)-\varepsilon.
\]

We now apply the standard Misiurewicz entropy
estimate.

\begin{lemma} \label[lemma]{lem:block}
Let $\lambda$ be a probability measure, $n\ge t\ge1$, and
\begin{equation*}
 \mu_n=\frac1n\sum_{j=0}^{n-1}(f^j)_*\lambda.
\end{equation*}
For a finite partition $\mathcal Q$
\begin{equation}\label{eq:block}
 \frac1nH_\lambda(\mathcal Q^n)
 \le\frac1tH_{\mu_n}(\mathcal Q^t)
 +\frac{2t\log |\Qq|}{n}.
\end{equation}
\end{lemma}

The proof is due to \rev{Misiurewicz} \rev{\cite{Misiurewicz1976}}. See also \rev{\cite{ParmenterPollicott2022}} for all the details.

For each fixed $m\geq 1$, the block entropy estimate gives
\begin{equation*}
\frac{1}{n_j}H_{\lambda_{n_j}}(\eta^{n_j})
\leq
\frac{1}{m}H_{\mu_j}(\eta^m)
+\frac{2m\log|\eta|}{n_j}.
\end{equation*}

Since $\mu(\partial\eta)=0$ and $\mu$ is invariant,
we have $\mu(\partial\eta^m)=0$. Thus, by weak
convergence,
\begin{equation*}
H_{\mu_j}(\eta^m)\longrightarrow H_\mu(\eta^m).
\end{equation*}

Letting $j\to\infty$ gives
\begin{equation*}
\gamma(W)-\varepsilon
\leq \frac{1}{m}H_\mu(\eta^m).
\end{equation*}
Letting $m\to\infty$, we obtain
\begin{equation*}
\gamma(W)-\varepsilon
\leq h_\mu(\overline F,\eta)
\leq h_\mu(\overline F).
\end{equation*}

Since $\varepsilon>0$ was arbitrary, it follows
from the variational principle that
\begin{equation*}
h\leq\gamma(W)\leq h_\mu(\overline F)\leq h.
\end{equation*}

Consequently,
\begin{equation*}
\gamma(W)=h_\mu(\overline F)=h,
\end{equation*}
and $\mu$ is a measure of maximal entropy.

\subsection{Return to the original regular billiard}

The entropy $h_{top}(f)$ is finite and positive. We can assume $\mu$ is ergodic. If not, all ergodic components have entropy at most $h$ and since their average equals $h$, they must be MMEs as well.

By \rev{Lemma \ref{lem:boundary-mass}}, no such positive-entropy component charges $D$. Invariance then excludes every iterate of $D$. In particular the fixed poles have zero mass. Hence $\mu(M_{reg})=1$.

Every invariant probability on $M_{reg}$ can be regarded as an invariant probability on $\overline{M}$, and therefore has metric entropy at most $h$. The constructed regular measure has entropy $h_{top}(f)$. 

Therefore there exists a measure of maximal entropy for the Bunimovich stadium map.

\section{Uniqueness of MME}

The existence argument in Section~\ref{sec:existence-of-mme} constructs a maximizing measure from the terminal-length growth of an unstable interval. To prove uniqueness, we construct reference measures on all local unstable intervals, compare them along stable manifolds, and identify the unstable conditional measures of every MME with the same normalized reference family. We first fix the induced histories and the class of intervals used in this construction.

\subsection{Induced histories and past intervals}

We retain the collision map $F$, the entropy $h=\topent(\hF)>0$, and the first/last essential section $Y$ from \eqref{eq:essential-section}. Let $Y_0$ be the same finite-label first/last test before removal of the full singularity saturation, so $Y=Y_0\cap M_{\mathrm{reg}}$. The return map is $T=F^{\RR}$ as in \eqref{eq:first-return}. Put
\begin{equation}\label{eq:induced-return-sums}
 \RR_0=0,\qquad
 \RR_k(x)=\sum_{j=0}^{k-1}\RR(T^jx),\qquad
 T^kx=F^{\RR_k(x)}x.
\end{equation}
Thus $k$ counts essential returns, while $\RR_k$ counts physical
collisions. Every exponential weight $e^{-t\RR_k}$ below uses physical collision time.

Geometric return branches are formed on their full finite-history
intervals in $Y_0$. Points that encounter a later cut are removed only after these intervals have been formed. This convention retains the connected intervals supplied by Proposition~\ref{prop:curve-geometry}.
A regular cap trajectory has another essential collision in finite
time. A nongrazing circular run has positive angular advance and leaves its semicircle after finitely many impacts; after it leaves a cap, its nonzero horizontal velocity carries it across the rectangle after finitely many flat collisions. The same argument applies backwards. Future singular points on a genuine unstable interval form a countable set of intersections with finite forward cuts, and hence have zero arclength. We therefore use the completed geometric intervals when integrating arclength, and the regular return domain for the invariant partitions.

Let $\mathcal A$ be the countable partition recording one complete
essential excursion, including its return duration. More precisely, on $\{\RR=r\}$ its code records the regular $\Pp$-labels at physical times $-1,0,\ldots,r$. These adjacent endpoint labels determine whether both endpoints belong to $Y$ and determine the present physical cell at the terminal endpoint. This is a partition by complete physical words and no Markov transition property is imposed. Define
\begin{equation}\label{eq:induced-past}
 \mathcal A^k=\bigvee_{j=0}^{k-1}T^{-j}\mathcal A,
 \qquad
 \xi_Y^u=\bigvee_{j\ge0}T^j\mathcal A.
\end{equation}
The induced past includes the {current} return word. It is distinct from the physical past partition $\xi^u$ used in
\textsection \ref{sec:unstable-manifolds}.

Each return word records every collision in its excursion, and any fixed finite physical past is contained in a sufficiently long negative return history. The current return word adds only a finite forward clipping. Consequently Proposition~\ref{prop:past-future-fibres} and Proposition~\ref{prop:curve-geometry} identify the completed atoms of $\xi_Y^u$ with genuine unstable intervals clipped by their current return word. Their graph coordinates and endpoints are measurable. For the positive-entropy measures used below, these intervals are nondegenerate almost everywhere, and their endpoints have zero conditional mass.

A {child} $A$ of an atom $C\in\xi_Y^u$ is an atom of
$T^{-1}\xi_Y^u$ contained in $C$. Since
\begin{equation}\label{eq:induced-full-image}
 T^{-1}\xi_Y^u=\xi_Y^u\vee T^{-1}\mathcal A,
 \qquad
 TA=\xi_Y^u(Tx)\quad(x\in A),
\end{equation}
each child maps onto the full next past atom. This is an identity of partitions on the regular return domain. The current return time is constant on $C$, and hence on each child, we'll denote this by $\RR(A)$.

For $k\ge1$, the $k$-step children of $C$ are the atoms of $T^{-k}\xi_Y^u$ contained in $C$. Explicitly,
\begin{equation}\label{eq:induced-k-children}
 T^{-k}\xi_Y^u
 =\xi_Y^u\vee\bigvee_{j=1}^{k}T^{-j}\mathcal A,
 \qquad
 (T^{-k}\xi_Y^u)|_C=\mathcal A^{k+1}|_C.
\end{equation}
For such a child $B$, $\RR_k$ is constant on $B$ and
$T^kB=\xi_Y^u(T^kx)$. The conditional $k$-step children used in the entropy calculation below must therefore be distinguished from the unconditional $k$-word partition $\mathcal A^k$ used in the return counts. The former add $k$ future words to the current past atom whereas the latter record the first $k$ excursions.

\subsection{Inducing and finite information}

Let $\mu$ be any ergodic MME and
$\nu=\mu|_Y/\mu(Y)$. Lemma~\ref{lem:essential-mass} gives a common positive
lower bound on $\mu(Y)$. The induced probability is ergodic and
$T$-invariant, and Kac's formula and Abramov's entropy formula give
\begin{equation}\label{eq:induced-mme}
 \int\RR\,d\nu=\frac1{\mu(Y)}<\infty,
 \qquad
 h_\nu(T)=h\int\RR\,d\nu.
\end{equation}
For the entropy formula see \cite{Abramov1959}.

There is a constant $C_0$ bounding the number of excursion words of any prescribed duration. Moreover, an excursion is either a first-to-last run on one cap or a last-to-first crossing to the opposite cap with alternating flat collisions between. The adjacent endpoint labels contribute only finitely many choices. Hence
\[
 H_\nu(\mathcal A)\le H_\nu(\RR)+\log C_0<\infty.
\]

The two-sided return code recovers the physical generating code, so $\mathcal A$ generates for $T$ on this regular domain. The finite-entropy chain rule therefore gives
\begin{equation}\label{eq:induced-conditional-entropy}
 H_\nu(T^{-k}\xi_Y^u\mid\xi_Y^u)=k h_\nu(T)
 \qquad(k\ge1);
\end{equation}
see \cite[Chapter~4]{Walters1982}. We write
$\nu=\int\nu_C\,d\widehat\nu(C)$ for disintegration over $\xi_Y^u$.

\subsection{The class of local unstable intervals}

Let $\mathcal W^u$ consist of admissible local unstable intervals in $Y_0$, contained in one present $\Qq$-cell, with length at most the uniform bound $\mathsf L$ from Proposition~\ref{prop:curve-geometry}. It includes the nondegenerate completed past atoms above and all their
subintervals. Smooth descendants are unstable intervals and a terminal image crossing a present physical-cell boundary is subdivided at those finitely many cuts. 

The finite-history counts, local incidence, and one-interval-per-word properties are those proved in Proposition~\ref{prop:curve-geometry}, Lemma~\ref{lem:incidence-of-short-curves}, and
Corollary~\ref{cor:refined-counting}. In particular, $c_n$ counts regular $\Pp^n$-atoms and $c_n\le C_\epsilon e^{(h+\epsilon)n}$.
For the essential-map geometry we use the cone and genuine-manifold results of \cite{ChernovZhang2007}, including bounded curvature of genuine manifolds and uniform expansion in the Euclidean and $\rho$-metrics. The smooth-branch image-length estimate is \begin{equation}\label{eq:sqrt-return-image}
 |TV|\le C|V|^{1/2}
\end{equation}
for a genuine unstable interval $V$ on which $T$ is smooth
\cite{ChernovZhang2007}. The finite broad-cone expansion and the derivative bounds needed below are stated in \textsection \ref{sec:essential-geometry}.

\section{Reference unstable measures}

The aim of this section is to introduce a family of reference measures depending on some $t>h$ with a uniform normalisation $D_t$ whose limits will be the candidate for the unique MME. We show that the normalisation tends to infinity as we take $t \rightarrow h$.

Recall in the construction above we define the normalising constant and sequence of reference measures
\begin{equation*}
 Z_n(W)=\int_WJ_WF^n\,dm_W  \qquad
 \lambda_{n,W}(A)=\frac1{Z_n(W)}\int_AJ_WF^n\,dm_W.
\end{equation*}
Here we introduce a subscript on the measure to emphasize on which leaf it's defined. For uniqueness we consider a normalisation common to all intervals. Consider the sum defined for $t>h$ by
\begin{equation}\label{eq:abel}
 \Gamma_{t,W}(A)=\sum_{n\ge0}e^{-tn}\int_{A\cap W}J_WF^n\,dm_W.
\end{equation}
Equivalently,
\begin{equation*}
 \Gamma_{t,W}=\sum_{n\ge0}e^{-tn}Z_n(W)\lambda_{n,W}.
\end{equation*}
All integrals are sums over regular smooth branches. The word-count bound implies
\begin{equation}\label{eq:weakbound}
 \mathsf D_t:=\sup_{W\in\mathcal W^u}\Gamma_{t,W}(W)
 \le C \mathsf L\sum_{n\ge0}e^{-tn}c_{n+1}<\infty.
\end{equation}
The normalization $\mathsf D_t$ will be used on every leaf. Normalizing each interval separately would not preserve their relative masses. For now though we use local normalization to compare against the conditional probability of an invariant measure.

For a full past atom $C$, set $M_t(C)=\Gamma_{t,C}(C)$ and $\rho_{t,C}=\Gamma_{t,C}/M_t(C)$. 

These are measurable kernels. The past atoms, their graph coordinates and endpoints are measurable, and the integrands in \eqref{eq:abel} are measurable on every finite physical branch. Moreover,
\[
 0<|C|\le M_t(C)\le\mathsf D_t<\infty
\]
for $\widehat\nu$-almost every $C$. Thus $\log M_t(C)$ is finite almost everywhere, although it need not be integrable.

\subsection{The entropy defect is a relative entropy}
For a probability vector $p$ and a positive subprobability vector $q$, write
\[
 \Dd(p\Vert q)=\sum_A p(A)\log\frac{p(A)}{q(A)},
 \qquad 0\log0=0.
\]
By Jensen's inequality, this is non-negative.

\begin{proposition}\label{prop:relative-entropy}
Let $\nu$ be the induced probability measure of an ergodic MME. For $A \in C \cap T^{-1}\xi_Y^u$, let $p_C(A)=\nu_C(A)$ be it's conditional distribution. Then
\begin{equation}\label{eq:subprob}
 q_{t,C}(A):=e^{-t\RR(A)}\frac{M_t(TA)}{M_t(C)}
\end{equation}
is a subprobability distribution and
\begin{equation}\label{eq:kl-exact}
 \int\Dd(p_C\Vert q_{t,C})\,d\widehat\nu(C)
 =(t-h)\int \RR\,d\nu.
\end{equation}
For $B \in C \cap \bigcap_{i=1}^{k}T^{-k}\xi_Y^u$, define the distribution $r_{t,C}^{(k)}(B) = \rho_{t,C}(B)$ and $p_C^{(k)} = \nu_C(B)$. Then
\begin{equation}\label{eq:kl-actual}
 0\le\int\Dd(p_C^{(k)}\Vert r_{t,C}^{(k)})\,d\widehat\nu(C)
 \le (t-h)k\int \RR\,d\nu.
\end{equation}
\end{proposition}

\begin{proof}
On a child $A$ with $\RR(A) = r$, splitting equation \rev{\eqref{eq:abel}} at the first return gives
\begin{equation*}
    \Gamma_{t,C}(A) = \sum_{n=0}^{r-1}e^{-tn}\int_{A}J_CF^n\,dm_C +  e^{-tr}M_t(TA).
\end{equation*}
Then $\sum_{A} q_{t,C}(A) \leq 1$ and so $q_{t,C}$ is a subprobability vector.

Write $\nu_t(x) = \log M_t(\xi_Y^u(x))$. Defining
\begin{equation*}
    \mathcal{I}_t(x) = -\log q_t(x) = t\RR(x)+\nu_t(x) -\nu_t(Tx) \geq 0.
\end{equation*}

Since $\nu_t$ is finite a.e. (equation \rev{\eqref{eq:weakbound}}) then
\begin{align*}
    \nu(|\nu_t \circ T^n|>\epsilon n ) = \nu(|\nu_t |>\epsilon n ) \rightarrow 0 \quad \text{as } n\rightarrow \infty. 
\end{align*}
Therefore,
\begin{equation} \label{eq:convergence-in-probability}
    \frac1n \sum_{i=0}^{n-1}\mathcal{I}_t\circ T^i \rightarrow t \int \RR d\nu \quad \text{in probability.}
\end{equation}
Additionally, $\mathcal{I}_t$ is integrable and therefore
\begin{equation*}
    \frac1n \sum_{i=0}^{n-1}\mathcal{I}_t\circ T^i \rightarrow \int \mathcal{I}_t d \nu.
\end{equation*}
To see this, for any integer $b$ apply the Birkhoff ergodic theorem to $\mathcal{I}_t^b = \mathcal{I}_t \wedge b$,
\begin{equation*}
     \liminf_{n \rightarrow \infty} \frac1n \sum_{i=0}^{n-1}\mathcal{I}_t\circ T^i \geq  \liminf_{n \rightarrow \infty}\frac1n \sum_{i=0}^{n-1}\mathcal{I}_t^b\circ T^i \geq \int \mathcal{I}_t^b d\nu.
\end{equation*}
If $\inf \mathcal{I}_t d\nu = \infty$ then by the monotone convergence theorem as $b \rightarrow \infty$ 
\begin{equation*}
    \liminf_{n \rightarrow \infty} \frac1n \sum_{i=0}^{n-1}\mathcal{I}_t\circ T^i \rightarrow \infty \quad \text{a.e.}
\end{equation*}
This contradicts equation \rev{\eqref{eq:convergence-in-probability}} and therefore $\mathcal{I}_t$ is integrable.

Also,
\begin{equation*}
    \int H(p_C) d\widehat\nu(C) = H_\nu(T^{-1}\xi_Y^u \mid \xi_Y^u) = h_\nu(T) = h \int \RR d\nu.
\end{equation*}
\rev{where we've used equation \ref{eq:induced-conditional-entropy} and Abramov's formula \rev{\cite{Abramov1959}}.}

To conclude the first part of the theorem
\begin{align*}
    \int\Dd(p_C\Vert q_{t,C})\,d\widehat\nu(C) & = \int \sum p_C(A) \log \frac{p_C(A)}{q_{t,C}(A)} d\widehat\nu(C) \\
    & = \int \mathcal{I}_t d\nu - \int H(p_C)d\widehat\nu(C) \\
    & = t \int \RR d \nu - h \int \RR d\nu.
\end{align*}

For the second part of the theorem follows by an analogous calculation using $\RR_k = \sum_{i=0}^{k-1}\RR\circ T^i$.    
\end{proof}

\begin{corollary}
    There is a $c>0$ such that $D_t \geq \frac{c}{t-h}$ for $t>h$ sufficiently close to $h$.
\end{corollary}

\begin{proof}
    Let $\alpha_C = \sum_{A \in C \cap F^{-1}\xi_Y^u} q_{t,C}(A)$. Again truncating at the first return time gives,
    \begin{align*}
        M_t(C) = \sum_A \Gamma_{t,W}(A) & = \sum_A \left( \sum_{n=0}^{\RR(A)-1} \left(e^{-tn}\int_{A\cap W} J_WF^n dm_W \right) +  e^{-t\RR(A)} M_t(FA) \right). 
    \end{align*}
    Dividing through by $M_t(C)$
    \begin{align*}
        1   & \geq \left(\frac1{M_t(C)}\sum_A \int J_WF^0 dm_W \right) + \alpha_C \\
        & \geq \frac{|C|}{M_t(C)} + \alpha_C.
    \end{align*}
    Using Jensen's inequality
    \begin{equation*}
        D(p_C||q_{t,C}) \geq -\log\alpha_C \geq 1-\alpha_C \geq \frac{|C|}{M_t(C)}.
    \end{equation*}
    Fix some MME $\nu$ and integrate with respect to $\widehat\nu_C$. Using Proposition \rev{\ref{prop:relative-entropy}},
    \begin{equation*}
        (t-h)\int \RR d\nu \geq \int \frac{|C|}{M_t(C)} d\widehat\nu_C \geq \frac{C_0}{D_t},
    \end{equation*}
    for some $C_0 \in (0, \infty)$.
    Moreover, collecting the constants and calling the result $c$,
    \begin{equation*}
        D_t \geq \frac{c}{t-h}.
    \end{equation*}
\end{proof}

The important implication here is that $D_t \rightarrow \infty$ as $t \rightarrow h$.

\section{Weighted counts for return histories}

An excursion in $Y$ which we call an essential collision, is a collision with a cap $C_{L,R}$ and either the first in a run of collisions with that cap, or the last of the run. There is a constant $C_0$ bounding the number of physical excursion words for each return time $r$ (for example, $C_LC_L\dots C_L$ in either direction or $C_LT_0B_0\dots C_R$). Therefore the number $a_{k,N}$ of possible words with $k$ essential collisions with $N$ total physical collisions satisfies,
\begin{equation*}
    a_{k,N} \leq C_0^k \binom{N-1}{k-1}.
\end{equation*}
A physical $\Pp$ itinerary at times $-1,\dots,N$ determines the boundary components at collisions $-1,\dots,N+1$. In particular, it determines which collisions are essential and hence all essential returns and complete excursion words. Therefore,
\begin{equation*}
    a_{k,N} \leq c_{N+2}.
\end{equation*}

Define the following weighted sums over the return times
\begin{equation*}
    \mathcal{B}_0 = 1 \quad \mathcal{B}_k := \sum_{A \in \mathcal{A}^k} e^{-h\RR_k(A)} = \sum_{N = k}^\infty a_{k,N}e^{-hN} \quad (k\geq1).
\end{equation*}

\begin{lemma} \label{lem:weighted-return-count}
    The counts $\mathcal{B}_k$ satisfy $\mathcal{B}_k = e^{o(k)}$ and $\mathcal{B}_k \geq 1$ for every $k$.
\end{lemma}

\begin{proof}
    Split the sum at $N = Ak$. For $N \leq Ak$
    \begin{align*}
        {\sum_{k\leq N \leq Ak} a_{k,N}e^{-hN}} & \leq \sum_{k\leq N \leq Ak} c_{N+2} e^{-hN} \leq C_\epsilon \sum_{k\leq N \leq Ak} e^{(h+\epsilon)N}e^{-hN} \\
        & \leq C_\epsilon (AK+1) e^{Ak\epsilon}.
    \end{align*}
    For the remaining terms
    \begin{align*}
        {\sum_{N > Ak} a_{k,N}e^{-hN}} & \leq \sum_{N > Ak} C_0^k \binom{N-1}{k-1} e^{-hN} \leq C_0^k e^{-Akh/2} \sum_{N > Ak} \binom{N-1}{k-1} e^{-hN/2} \\
        & \leq e^{-Akh/2} \left(\frac{C_0}{e^{h/2}-1}\right)^k.
    \end{align*}
    Choose $A$ so that this decays exponentially (i.e. $\frac{C_0e^{-hA/2}}{e^{h/2}-1}<1$) and then let $\epsilon \rightarrow 0$.

    For the lower bound, consider an MME $\mu$ and let $\nu$ be the induced measure on $Y$. As discussed above, $\mathcal{A}$ is generating and has finite entropy, then
    \begin{equation*}
        H_\nu(\mathcal{A}^k) = -\sum_A \nu(A)\log \nu(A).
    \end{equation*}

    Let $q(A) = \frac{e^{-h\RR_k(A)}}{\mathcal{B}_k}$. Then by definition $\sum_A q(A) = 1$. Consider
    \begin{equation*}
        D(\nu ||q) = \sum_A \nu(A) \log \frac{\nu(A)}{q(A)}.
    \end{equation*}
    Expanding out the expressions,
    \begin{equation*}
        \log \frac{\nu(A)}{q(A)} = \log \nu(A) + \log h\RR_k(A) + \log \mathcal{B}_k.
    \end{equation*}
    Moreover
    \begin{align*}
        0 \leq D(\nu ||q) & = -H_\nu(\mathcal{A}^k) + h\sum_A \nu(A)\RR_k(A) + \sum_A \nu(A) \mathcal{B}_k \\
            & = -H_\nu(\mathcal{A}^k) + h \int \RR_k d\nu + \log \mathcal{B}_k.
    \end{align*}
    Therefore, 
    \begin{equation*}
        0 \leq H_\nu(\mathcal{A}^k) - h\int \RR_k d \nu \leq \log\mathcal{B}_k.
    \end{equation*}
    In particular, $\mathcal{B}_k \geq 1$.
\end{proof}

Consequently, every $a>0$ satisfies
    \begin{equation*}
        \sum_{k\geq 1} \mathcal{B}_k(k+1)^a \Lambda^{-ak} < \infty
    \end{equation*}
where $\Lambda$ is the expansion constant per return to $Y$.

\section{Geometry of one essential return}
\label{sec:essential-geometry}

In this section we cite two results. The first on the invariance and expansion of cones, the second bounding derivatives of the induced map by considering consecutive return times. These are both corollaries of results in \rev{\cite{ChernovZhang2007}}. For ease of notation we assume the caps are scaled to have radius one.

\begin{lemma} \label{lem:cone-lemma}
The cones
    \begin{equation*}
 C^u=\{(ds,d\varphi):-1\leq d\varphi/ds\leq0\},
 \qquad
 C^s=\{(ds,d\varphi):0\leq d\varphi/ds\leq1\}
\end{equation*}
are respectively forward and backward invariant for the essential map. There are $c>0$ and $\Lambda>1$ such that expansion of unstable cone curves, and inverse expansion of stable cone curves, are at least $c\Lambda^k$ over $k$ smooth induced iterates. 

There is also a constant $\sigma>0$ such that unstable slopes at first-cap collisions and stable slopes with at least one future essential step at last-cap collisions satisfy
\begin{equation}\label{eq:essential-strong-margins}
 a^u\le-\sigma\quad\text{at first-cap collisions},
 \qquad
 a^s\ge\sigma\quad\text{at last-cap collisions}.
\end{equation}
\end{lemma}

\begin{lemma}\label{lem:roofderivative}
On a return branch with $\RR(x)=r$ and $\RR(Tx)=r'$, one has
\begin{equation}\label{eq:roof-derivative}
 \|DT(x)\|\leq C(1+r)(1+r+r').
\end{equation}
For a word specifying $r_0,\ldots,r_k$ and
$N=r_0+\cdots+r_k$, consequently
\begin{equation}\label{eq:iterated-roof-derivative}
 |T^kI|\leq C^k(1+N)^{2k}|I|
\end{equation}
for every subinterval in that word.
\end{lemma}

\section{Uniform mass bounds on short intervals}

Define
\begin{equation*}
    B_{t,W}(A) = \int_A \sum_{n=0}^{\RR(x)-1}e^{-tn}J_WF^n(x)dm_W(x), \quad\quad \Gamma_{t,W}'= \Gamma_{t,w} - B_{t,w}.
\end{equation*}
Splitting $A$ into admissible curves $I_i$, Proposition \rev{\ref{prop:curve-geometry}} tells us $A\cap I_i$ is at most one interval of length at most $\mathsf L$. Call $C_0$ the bound on the number of such pieces in $A$. Then 
\begin{equation} \label{eq:initial-excursion-mass-bound}
    B_{t,W}(W)\leq C_0 \mathsf L \sum_{n=0}^{\infty}e^{-tn} \leq \frac{C_0 \mathsf L}{1-e^{-h}} = C'.
\end{equation}

This section aims to prove that there is a H\"older type bound on $\Gamma_{t,W}'/D_t$ independent of $t$. This will be made explicit below.

\subsection{A weighted transfer operator}

Motivated in part by the non-stationary operator in \rev{\cite{ClimenhagaParmenter}}, define a transfer operator which weights and pulls measures from terminal unstable intervals back to a source intervals.

Define the operator which acts of $\{\Gamma_{t,W}\}\cup\{B_{t,W}\}$ for $W\in\mathcal{W}^u$,
\begin{equation*}
    (\mathcal{L}_t\zeta)_W(A) = \sum_{r\geq0} \sum_a e^{-tr}\zeta_{TW_{r,a}}(T(A\cap W_{r,a})),
\end{equation*}
where $W_{r,a}$ is the portion of $W$ which has first return time $r$ and finite branch history $a$.  

Truncating the sum at the first return time and applying the definition of $\mathcal{L}_t$ gives
\begin{equation} \label{eq:gamma-def}
    \Gamma_{t,W} = B_{t,W} + (\mathcal{L}_{t}\Gamma_t)_{W} \quad \Gamma_{t,W}' = (\mathcal{L}_tB_t)_{W} + (\mathcal{L}_t\Gamma_t')_{W}.
\end{equation}

Lemma \ref{lem:roofderivative} bounds the derivative in terms of the current and next return times. We perform a change of density to also depend on the same two return times. Define
\begin{equation} \label{eq:gamma-prime-def}
    \tilde \Gamma_t' = e^{t\RR/2} \Gamma_t'.
\end{equation}
It is finite because for a fixed $r$ and history $a$,
\begin{equation*}
    \tilde \Gamma_{t,W}'(W_{r,a}) = e^{-tr/2}\Gamma_{t,TW}(TW_{r,a}) \leq e^{-rt/2} D_t. 
\end{equation*}
Therefore letting $C_0$ be the number of return branches of duration $r$, there is a constant $C_0'$ such that 
\begin{equation} \label{eq:conjugated-mass-bound}
    \sup_W \tilde \Gamma_{t,W}' (W) \leq C_0 \sum_r e^{-tr/2}D_t \leq C D_t.
\end{equation}
Note that multiplying $\Gamma_t$ by $e^{t\RR/2}$ would in general be invalid as the zeroth time term could already have infinite integral. 

By substituting equation \rev{\eqref{eq:gamma-prime-def}} in equation \rev{\eqref{eq:gamma-def}}, the conjugated operator is defined by $(\tilde{\mathcal{L}}_t \zeta)_W = (e^{t\RR/2} \mathcal{L}_t(e^{-t\RR/2}\zeta))_W$. 
Notice the weight in the definition, is $e^{t(\RR/2 - \RR - \RR\circ T/2)} = e^{-t(\RR +\RR\circ T)/2}$. This comes from the fact that the first $e^{-r\RR/2}$ is acting on $\zeta_{TW_r}$ and so the weighting is the second return time of the original piece $W$. Iterating the operator $k$ times, the weight on a piece of $W$ that has return times $r_0,\dots,r_k$ is  
\begin{equation} \label{eq:weight-of-operator}
   w_{k,t} = e^{-t(\frac{r_0}{2} + \sum_{i=1}^{k-1}r_i + \frac{r_k}{2})}.
\end{equation}

Write $\tilde{g} = e^{t\RR/2} \mathcal{L}_tB_t$ then we have the equation
\begin{equation}
    \tilde{\Gamma}_t' = \tilde{g}_t + \tilde{\mathcal{L}}_t\tilde{\Gamma}_t'.
\end{equation}

We now show that we have nice control of $\tilde{g}_t$.

\begin{lemma} \label{lem:source-holder-bound}
    Uniformly for $t \in [h,h+1]$ and $U \subset W \subset \mathcal{W}^u$
    \begin{equation}
        \tilde{g}_{t,W}(U) \leq C |U|^{1/2}.
    \end{equation}
\end{lemma}

\begin{proof}
    Partition $U$ into smooth return branches $I_{r,a}$ where $r$ is the return time of the branch and $a$ keeps track of which branch you're on. Then 
    \begin{equation*}
        \tilde{g}_{t,W}(I_{r,a})= e^{tr/2} (\mathcal{L}_tB_t)_W(I_{r,a}) = e^{-tr/2}B_{t,TI_{r,a}}(TI_{r,a}).
    \end{equation*}
    Moreover,
    \begin{equation*}
        B_{t,TI_{r,a}}(TI_{r,a}) = \int_{TI_{r,a}}\sum_{n=0}^{\RR(x)}e^{-tn}J_{TW}F^n(x) dm_{TW}(x).
    \end{equation*}

    Let $b_{t,TI_{r,a}}(x)=\sum_{n=0}^{\RR(x)}e^{-tn}J_{TW}F^n(x)$ denote the density in the integral. 
    Recall that $x\in Y$ is either the first or last in a sequence of cap collisions. If $x$ is the first then \cite{ChernovZhang2007} tells us that the derivative is bounded, $J_{TW}F^n(x) \leq C(n+1)$. Then $b_{t,TI_{r,a}}(x)$ is bounded. If $x$ is the last collision then it may undergo many reflections between parallel walls. Letting $c = cos \varphi(x)$. \cite{ChernovZhang2007} gives a constant $l$ with $|v_y|\geq lc^2$. Using methods in \cite{ChernovZhang2007}, in particular unfolding the flat reflections and differentiating the collision time equation, one can show that there exists some $C$ with $||DF^n||\leq C(n+1)c^{-2}$. Therefore $b_{t,TI_{r,a}} \leq C'c^{-2}$ (for some C'). Additionally, \cite{ChernovZhang2007} gives $c > l/(r+2)$. 
    

    Then in both cases, $b_{t,TI_{r,a}} \leq C(r+2)^2$ and so
    \begin{equation*}
        B_{t,TI_{r,a}}(TI_{r,a}) \leq C(r+2) |TI_{r,a}| < C(r+2)|I_{r,a}|^{1/2}.
    \end{equation*}
    Using Cauchy-Schwarz,
    \begin{equation*}
        \tilde{g}_{t,W}(U) \leq C\left(\sum_{r,a} e^{-tr}(r+2)^4\right)^{1/2} \left(\sum_{r,a}|I_{r,a}|\right)^{1/2} \leq C' |U|^{1/2}.
    \end{equation*}
    \end{proof}

    \begin{lemma} \label{lem:theta-lemma}
        There exist $k\geq1$, $0<\alpha\leq 1/2$, $\delta>0$ and $\theta<1$ such that, uniformly for $t \in [h,h+1]$
        \begin{equation} \label{eq:theta-bound}
            \sup_{|U|<\delta} \sum_{k+1\text{-return words  meeting $U$}} \omega_{k,t}(C^k(1+N)^{2k})^\alpha \leq \theta,
        \end{equation}
        where $N$ is the number of the physical collisions for the corresponding $k+1$ return collisions.
    \end{lemma}

    \begin{proof}
        Choose $k$ large such that $\sum_{N\geq k+1} K_{N+O(1)}e^{-hN/2} < 1/4$. Let $N$ be the number of physical collisions for $k$ returns. Then by the definition $w_{k,t} \leq e^{-hN/2}$. Additionally, for a fixed $N$ there is a $\delta>0$ such that if $|U|<\delta$ then by Lemma \rev{\ref{lem:bounded-intersections}} there are at most $K_{N+O(1)}$ return words meeting $U$. This is almost the $\alpha = 0$ case of the equation \rev{\eqref{eq:theta-bound}}. By the dominated convergence theorem, taking $\alpha>0$ small enough implies that 
        \begin{equation*}
            \sum_{N\geq k+1} K_{N+O(1)}e^{-hN/2}(C^k(1+N)^{2k})^\alpha < 1/3.
        \end{equation*}
        
        To relate this back to equation \rev{\eqref{eq:theta-bound}}. The scale for $\delta$ must be independent of $N$ otherwise we could have $\delta_N\rightarrow 0$. 

        Recall that $a_{k+1,N} \leq C_0^{k+1}\binom{N-1}{k}$ is a bound on the total number of $k+1$ returns in $N$ collisions. Then the bound for $N>M$ for $M$ large enough is
        \begin{equation} \label{eq:counting-for-dagger}
            \sum_{N>M} a_{k+1,N} e^{-hN/2}(C^k(1+N)^{2k})^\alpha \leq C_0^{k+1}C^{k\alpha}  \sum_{N>M} \binom{N-1}{k}  e^{-hN/2}(1+N)^{2k\alpha} < 1/6
        \end{equation}

        Letting $\delta = \min\{\delta_N \text{ : }N\in\{k+1,M\}\}$.
        \begin{align*}
            \sup_{|U|<\delta} \sum_{k+1\text{-return words  meeting $U$}} \omega_{k,t}(C^k(1+N)^{2k})^\alpha  \leq & \sum_{N\geq k+1}  K_{N+O(1)}e^{-hN/2}(C^k(1+N)^{2k})^\alpha \\ & + \sum_{N>M} a_{k+1,N} e^{-hN/2}(C^k(1+N)^{2k})^\alpha \\
            & \leq 1/2.
        \end{align*}

    \end{proof}

    The above lemma is directly useful in showing a Lasota-Yorke type inequality. Defining the norms
    \begin{equation*}
        ||\zeta||_W = \sup_W \zeta_W(W), \quad \quad ||\zeta||_\alpha = \sup_{W,U\subset W} \frac{\zeta_W(U)}{|U|^\alpha}.
    \end{equation*}

     Then
     \begin{equation*}
         ||\tilde{\mathcal{L}}_t^k\zeta||_\alpha \leq \sup_{W,U\subset W, |U|<\delta} \frac{\tilde{\mathcal{L}}_t^k\zeta}{|U|^\alpha} + \sup_{W,U\subset W, |U|\geq\delta} \frac{\tilde{\mathcal{L}}_t^k\zeta}{|U|^\alpha}
     \end{equation*}

    The second term in the sum is bounded, 
    \begin{equation*}
        \frac{\tilde{\mathcal{L}}_t^k\zeta}{|U|^\alpha} \leq \frac{C_k}{\delta^\alpha}||\zeta||_w
    \end{equation*}
    
    Lemma \ref{lem:roofderivative} gives $|T^kV| \leq C^k (1+N)^{2k}|V|$ on every $k+1$-return history. Let $I \in U$ be a return branch of $U$. Then
    \begin{equation*}
        ||\zeta_{T^jI}||_\alpha \leq ||\zeta||_\alpha|T^kI|^\alpha \leq ||\zeta||_\alpha(C^k (1+N)^{2k}|I|)^\alpha
    \end{equation*}
    By the definition of $\tilde{\mathcal{L}}_t^k$ and Lemma \rev{\ref{lem:theta-lemma}},
    \begin{equation*}
        \sup_{W,U\subset W, |U|<\delta} \frac{\tilde{\mathcal{L}}_t^k\zeta}{|U|^\alpha} \leq \theta ||\zeta||_\alpha.
    \end{equation*}
    Therefore,
    \begin{equation} \label{eq:lasota-yorke}
        ||\tilde{\mathcal{L}}_t^k\zeta||_\alpha \leq \theta ||\zeta||_\alpha + C||\zeta||_w.
    \end{equation}

We now put together the above results in this section to prove.

\begin{proposition} \label{prop:interval-mass-bound}
    There is a $C>0$, $\alpha \in (0,1)$ and $\tau$ such that for $t\in(h,h+\tau)$ and any $U \subset W \in \mathcal{W}^u$
    \begin{equation}
        \frac{\Gamma_{t,W}'(U)}{D_t} \leq C |U|^\alpha.
    \end{equation}
    In addition, any limit of a weakly convergent subsequence of $\frac{\Gamma_{t,W}'(U)}{D_t}$ is also a weakly convergent subsequence for $\frac{\Gamma_{t,W}(U)}{D_t}$ and any limits satisfy the same H\"older bound.
\end{proposition}

\begin{proof}
    Partition $\tilde{\Gamma}_t'$ by $[\RR_j,\RR_{j+1})$,
    \begin{equation*}
        \tilde{\Gamma}_t' = \sum_{j\geq0} \tilde{\mathcal{L}}_t^j \tilde{g}_t.
    \end{equation*}
    We iteratively use equation \rev{\eqref{eq:lasota-yorke}} and the bound in equation \rev{\eqref{eq:conjugated-mass-bound}}.

    Fix $k$ as in equation \rev{\eqref{eq:lasota-yorke}}, define 
    \begin{equation*}
        \dagger^k = \sum_{i=0}^{k-1} \tilde{\mathcal{L}}_t^i \tilde{g}_t.
    \end{equation*}
    From equation \rev{\eqref{eq:conjugated-mass-bound}}
    \begin{equation*}
        ||\dagger^k||_w \leq C D_t.
    \end{equation*}
    By the estimates going into equation \rev{\eqref{eq:counting-for-dagger}} and Lemma \rev{\ref{lem:source-holder-bound}},
    \begin{align*}
        ||\tilde{\mathcal{L}}_t^j \tilde{g}_t||_\alpha \leq C \sum_{N\geq j+1} a_{j+1,N} e^{-hN/2}(C'^j(1+N)^{2j})^\alpha =: c_j.
    \end{align*}
    Define $A = \sum_{j=0}^{k-1} c_j$ so that $||\dagger^k||_\alpha \leq A$. 

    For $m>>k$, split $m$ into pieces of length $k$
    \begin{align*}
        ||\dagger^m||_\alpha & \leq ||\dagger^k||_\alpha + ||\tilde{\mathcal{L}}_t^k \dagger^{m-k}||_\alpha \leq A + \theta ||\dagger^{m-k}||_\alpha + C||\dagger^{m-k}||_w \\
        & \leq A + CD_t + \theta ||\dagger^{m-k}||_\alpha \\
        & \leq (A+CD_t) + \theta(A+CD_t + \theta ||\dagger^{m-2k}||_\alpha \\
        & \leq (A+CD_t)\sum_{i=0}^{n-1}\theta^i + \theta^n||\dagger^{m-nk}||_\alpha.
    \end{align*}
    Let $m\rightarrow \infty$ and by definition of $||\cdot||_\alpha$
    \begin{equation*}
       \tilde{\Gamma}_t'(U) \leq \frac{A+CD_t}{1-\theta}|U|^\alpha.
    \end{equation*}
    Divide by $D_t$. By definition, ${\Gamma}_t'(U) \leq \tilde{\Gamma}_t'(U)$ and we already know $D_t \rightarrow \infty$.

    Recall $\Gamma_t = B_t + \Gamma_t'$ and that $\sup_{W,t\geq h} B_{t,W}(W) \leq C$ and therefore $\sup_{w} |\Gamma_t-\Gamma_t'|/D_t \rightarrow 0$. 
\end{proof}

The last part of \rev{Proposition} \rev{\ref{prop:interval-mass-bound}} is crucial. Let $\Gamma_t'/D_t \rightarrow \mathfrak{m}_W(U)$ then $\mathfrak{m}_W(U) \leq C|U|^\alpha$ and so $\mathfrak{m}_W(\{x\}) = 0$ for any $x$.

\section{Mass near cuts}

\subsection{Forward cuts}\label{subsec:newcuts}
Let $\mathcal S_1^{\rm new}$ consist of the forward-generated boundaries separating the smooth complete first-return words of $T$, together with their accumulation vertices.  We include first/last-mode changes caused by the next physical collision, but exclude inherited unstable-type edges of the present section.  Thus $\mathcal S_1^{\rm new}$ is a geometric subset
of the phase space, not a collection of artificial endpoints of the unstable curve under consideration.

The explicit singularity description in \rev{\cite[\S2, Figs.~4--6]{ChernovZhang2007}} shows that the sliding and channel cut families accumulate at finitely many vertices, with the cut of index $r$ at distance $O(r^{-1})$ from its vertex.  There are at most $CN^d$ forward cut pieces with index at most $N$ for some fixed $d$; those of larger index lie in $C/N$ neighbourhoods of the limiting vertices.  

\textcolor{black}{
We use the first/last slope margins in
\eqref{eq:essential-strong-margins}, with the cap radius scaled to one.
At a first collision a genuine unstable slope is at most $-\sigma<0$, whereas a new forward cut has nonnegative slope. At a last collision, a boundary that aims directly at an unfolded join has slope 
$1-c/\tau\geq1/2$, since $\tau\geq2c$, where $c=\cos\varphi$.
A later forward cap cut of slope $b\geq0$ pulls back through the cross-cap step to slope
\[
 b_0=1-\frac{c(1+b)}{\tau(1+b)-c_1}
 \geq1-\frac{c}{c+a_*}\geq\sigma>0,
\]
where $\tau\geq c+c_1+a_*$ is the cross-cap surplus from
Lemma~\ref{lem:cone-lemma}. These are the forward cuts included above and 
inherited unstable-type edges are excluded. Thus their angles with genuine unstable curves are uniformly bounded away from zero.}

For an unstable arc $U$, let $E_\rho(U)$ be the union of its endpoint strips of length $C\rho$ and its intersections with the $C\rho$ neighborhood of $\mathcal S_1^{\rm new}$.  Forward cuts are uniformly transverse to genuine unstable curves.  Consequently the low-index part of $E_\rho(U)$ is covered by at most $CN^d$ intervals of length $C\rho$, and the high-index part by a fixed number of
intervals of length $C(N^{-1}+\rho)$.  Apply the interval-mass bound separately to these two families. This gives
\begin{equation}\label{eq:cut-envelope-bound}
 \frac{\Gamma'_{t,U}(E_\rho(U))}{\mathsf D_t}
 \leq C\bigl(N^d\rho^\alpha+N^{-\alpha}+\rho^\alpha\bigr).
\end{equation}
Choosing $N\asymp\rho^{-\alpha/(d+\alpha)}$ gives
\begin{equation}\label{eq:cut-envelope-power}
 \frac{\Gamma'_{t,U}(E_\rho(U))}{\mathsf D_t}
 \leq C\rho^\eta,
 \qquad \eta=\frac{\alpha^2}{d+\alpha}>0.
\end{equation}
Changing $\eta$ to a smaller positive exponent absorbs harmless polynomial constants.

\subsection{Comparing $g_t$ on close unstable intervals}
\label{subsec:source-continuity}

\begin{lemma}
\label{lem:source-transverse-continuity}
Let $W_1,W_2\in\mathcal{W}^u$ be genuine unstable intervals in the same present physical cell, represented as graphs over a common coordinate interval $J$
\[
 W_i=\{(s,f_i(s)):s\in J\},\qquad i=1,2.
\]
Suppose that $\|f_1-f_2\|_{C^1(J)}\leq\varepsilon$. Then, for every $0<\beta<1/2$, there exists $C_\beta>0$ such that,
uniformly for $t\in[h,h+1]$, the following hold.
\begin{enumerate}[label=\textup{(\roman*)}]
\item For every subinterval $I\subset J$, writing
\[
 I^{(i)}=\{(s,f_i(s)):s\in I\}\subset W_i,
 \qquad i=1,2,
\]
we have
\[
 \left|g_{t,W_1}(I^{(1)})-g_{t,W_2}(I^{(2)})\right|
 \leq C_\beta\varepsilon^\beta.
\]
\item For every Lipschitz function $a:W_1\to\mathbb R$, we have
\[
 \left|\int_{W_1}a\,dg_{t,W_1}
       -\int_{W_2}a_{\mathrm{coord}}\,dg_{t,W_2}\right|
 \leq C_\beta\varepsilon^\beta\|a\|_{\mathrm{Lip}},
\]
where
\[
 a_{\mathrm{coord}}(s,f_2(s))=a(s,f_1(s)),
 \qquad
 \|a\|_{\mathrm{Lip}}=\|a\|_\infty+\operatorname{Lip}(a).
\]
\end{enumerate}
The constant $C_\beta$ is independent of $W_1,W_2,I,t$ and
$\varepsilon$.
\end{lemma}

\begin{proof}
We prove that the measure $g_t=\mathcal{L}_tB_t$ changes continuously when the initial unstable interval changes.  Write the two genuine unstable intervals in a common chart as
\[
 W_i=\{(s,f_i(s)):s\in[A_i,B_i]\},\qquad i=1,2,
 \qquad \|f_1-f_2\|_{C^1}\leq\varepsilon\leq1.
\]
The graphs and the strip between them lie in one present physical cell.  Corresponding points have the same coordinate $s$.  For a subinterval $J\subset[A_i,B_i]$, put
$I_i(J)=\{(s,f_i(s)):s\in I\}$.  We will show that, for every
$0<\beta<1/2$,
\[
 |g_{t,W_1}(I_1(J))-g_{t,W_2}(I_2(J))|
 \leq C_\beta\varepsilon^\beta
\]
uniformly in $J$, the allowed curves, and $t\in[h,h+1]$.

After rewriting $g_{t,W}$ as a sum over intervals with the same first return and same physical collisions. The proof has three parts. First analysing the terminal distance of points with the same horizontal graph coordinate within a given smooth interval. We then show that the contribution to $g_t$ near cuts is small using Lemma \rev{\ref{lem:source-holder-bound}}. Putting these together and using integration by parts we attain the conclusion. 

Working from the definitions of $\mathcal{B}_{t,W}$ and $\mathcal{L}_t$, we can partition $g_{t,W}$ as follows,
\begin{equation}\label{eq:forcing-two-block}
 g_{t,W}(I)=\sum_{r\geq1}\sum_{n\geq0}\sum_\omega
 e^{-t(r+n)}
 \left|F^{r+n}\bigl(I\cap D_{r,n,\omega}\bigr)\right|.
\end{equation}
The domain $D_{r,n,\omega}$ records
\[
 \RR(x)=r,\qquad n<\RR(Tx),
\]
together with the complete regular physical word $\omega$ needed to specify the branch.  Given the last essential collision there is a finite number of physical collisions of length $r$ and so $\# \omega$ is finite.

\textcolor{black}{There are uniformly boundedly many words for each pair $(r,n)$. Choose the starting cap, first/last type, orientation, and the initial flat side when there is one. During a circular run the cap label is fixed; during a flat run the side labels alternate. The two prescribed lengths therefore leave only these boundedly many choices and their endpoint labels. Proposition~\ref{prop:curve-geometry} makes each nonempty word intersection one interval; no additional connected-component multiplicity occurs. Each terminal image has length at most $\mathsf L$. There are exactly $m$ pairs $r\geq1$, $n\geq0$ with $r+n=m$, so the part $r+n>P$ is at most}
\[
 C\sum_{m>P}m e^{-hm}\leq C(P+1)e^{-hP},
\]
where we use, for $q=e^{-h}<1$,
\[
 \sum_{m=P+1}^{\infty}m q^m
 =q^{P+1}\left(\frac{P+1}{1-q}
                   +\frac{q}{(1-q)^2}\right).
\]

Consideration for $m \leq P$ is much more involved. We first show that for $x_1\in W_1$ and $x_2\in W_2$ with the same collision history to time $P$ and distance $d(x_1,x_2)< \epsilon<1$, we have
\begin{equation*}
    d(F^{m}x_1,F^mx_2) \leq C (P+1)^d \epsilon^{1/2}.
\end{equation*}

We analyse each case in turn. Starting with a return that started from one cap and $T$ maps it to a point on the other cap. 

\subsubsection{Cross cap essential return}
Scale the cap radius to one.  Consider corresponding initial points $x_i=(s_i,\varphi_i)$ in the same retained word; in particular their initial distance is at most $C\varepsilon$.  Write $q_i$ for the physical boundary positions and $v_i$ for the outgoing unit velocities.  Since boundary arclength parametrises $q$ with unit speed, and the unit tangent and normal on a unit cap have bounded derivatives,
\[
 |q_1-q_2|+|v_1-v_2|\leq C\varepsilon.
\]
Indeed, in a fixed orientation
$v(s,\varphi)=\cos\varphi\,N_{\mathrm{in}}(s)
             +\sin\varphi\,\tau(s)$,
and the sine and cosine functions are Lipschitz.  For exactly
coordinate-matched points, $s_1=s_2$ and $q_1=q_2$.

Unfold the flat reflections.  The physical word fixes the translated target circle, with centre $O_m=O_0+(0,2m)$ and $|m|\leq r\leq P$. Consequently $|q_i-O_m|\leq C(1+P)$.  The collision equation is
\[
 |q_i+\lambda_i v_i-O_m|^2=1,
 \qquad
 \lambda_i=-A_i+\varsigma\sqrt{\Delta_i},
\]
where
\[
 A_i=(q_i-O_m)\cdot v_i,\qquad
 B_i=|q_i-O_m|^2-1,\qquad
 \Delta_i=A_i^2-B_i\geq0.
\]
The sign $\varsigma\in\{-1,1\}$ is fixed on the chosen physical
branch and is the same for the two points.  Direct subtraction gives
\[
 \begin{aligned}
 |A_1-A_2|
 &\leq |q_1-q_2|+|q_2-O_m|\,|v_1-v_2|
 \leq C(1+P)\varepsilon,\\
 |B_1-B_2|
 &\leq |q_1-q_2|\bigl(|q_1-O_m|+|q_2-O_m|\bigr)
 \leq C(1+P)\varepsilon,\\
 |\Delta_1-\Delta_2|
 &\leq |A_1-A_2|\,|A_1+A_2|+|B_1-B_2|
 \leq C(1+P)^2\varepsilon.
 \end{aligned}
\]
For $u\geq v\geq0$, $(\sqrt u-\sqrt v)^2=u+v-2\sqrt{uv}\leq u-v$.
Thus $|\sqrt u-\sqrt v|\leq\sqrt{|u-v|}$ for all $u,v\geq0$, and
\[
 |\lambda_1-\lambda_2|
 \leq |A_1-A_2|+\sqrt{|\Delta_1-\Delta_2|}
 \leq C(1+P)\sqrt\varepsilon.
\]
This estimate remains valid as either discriminant tends to zero.

The unfolded flight is a concatenation of at most $P$ physical flights, each bounded by the table diameter, so $|\lambda_i|\leq CP$. For the terminal positions $Q_i=q_i+\lambda_i v_i$,
\[
 |Q_1-Q_2|
 \leq |q_1-q_2|+|\lambda_1-\lambda_2|
                  +|\lambda_2|\,|v_1-v_2|
 \leq C(1+P)\sqrt\varepsilon.
\]
The fold back to the original table is the same isometry for both
points.  On a unit semicircle, an arclength separation $\theta\leq\pi$ and its chord satisfy
\[
 |Q_1-Q_2|=2\sin(\theta/2)\geq 2\theta/\pi.
\]
The terminal boundary coordinates therefore have the same bound.

The terminal collision angles cause no additional square-root loss. In the unfolded picture the outward normals are $N_i=Q_i-O_m$, and the corresponding tangents are fixed right-angle rotations of $N_i$. Thus their differences are bounded by $C|Q_1-Q_2|$. Reflection gives 
\[
 v_i^{\mathrm{out}}=v_i-2(v_i\cdot N_i)N_i.
\]
Equivalently, in fixed tangent orientations, the sine and cosine of the outgoing collision angle are the tangential component of $v_i$ and the outward normal component of $v_i$.  Hence
\[
 |(\cos\varphi'_1,\sin\varphi'_1)
   -(\cos\varphi'_2,\sin\varphi'_2)|
 \leq C\bigl(|v_1-v_2|+|Q_1-Q_2|\bigr).
\]
Since $\varphi'_i\in[-\pi/2,\pi/2]$, the same chord--arclength
inequality bounds $|\varphi'_1-\varphi'_2|$ by a constant times this quantity.  We have proved, in collision coordinates,
\[
 d(Tx_1,Tx_2)\leq C(1+P)\sqrt\varepsilon
\]
for a complete cross-cap return.  Both the position and angle estimates hold up to one-sided regular branch endpoints.

The restriction $n<\RR(Tx)$ in \rev{\eqref{eq:forcing-two-block}} leaves exactly the following possibilities.

\emph{(a) A cross-cap return ending at a first, but not last, cap
collision.}  The next essential return is the last collision on that same cap.  Before it, all collisions are circular shears.  On a fixed same-cap word the differential after $n$ such collisions is
\[
 \begin{pmatrix}1&-2n\\0&1\end{pmatrix},
\]
up to fixed coordinate orientations.  Its norm is $O(1+n)$, so it
multiplies the estimate above by a polynomial in $P$.

\emph{(b) A cross-cap return ending at a collision that is both first and last.}  Here the incomplete next excursion consists of flat hits. Such a cap collision is uniformly away from grazing.  To see this, put $\alpha=\pi/2-|\varphi|$.  The virtual circular collision immediately before and immediately after it must both lie outside the semicircle. Each is an angular advance $2\alpha$ away.  The distances to the two joins consequently satisfy $s\leq2\alpha$ and $\pi-s\leq2\alpha$,
after orienting $s$ along the circular motion.  Thus
\[
 \alpha\geq\pi/4,\qquad \cos\varphi\geq1/\sqrt2.
\]
After unfolding a partial flat run, its terminal horizontal coordinate is
\[
 q_x+(b_n-q_y)\frac{v_x}{v_y},\qquad |b_n|\leq C(n+1).
\]
Then using the previous subsection, 
\[
{d(F^{n+r}x_1,F^{n+r}x_2) \leq C \operatorname{poly}(P) d(Tx_1,Tx_2) \leq C \operatorname{poly}(P)\sqrt{\epsilon}.}
\]

\subsubsection{Remaining case, a same-cap complete return.}  The return itself is a shear. If it has length $r$, its target is the last collision in a cap visit of $r+1$ impacts.  
Using \rev{\cite{ChernovZhang2007}}, there are $r$ angular steps of size $2\alpha$ between the first and last impacts, and each of the two end gaps is at most $2\alpha$.  Therefore
$\pi\leq2(r+2)\alpha$.  Since $\sin\alpha\geq2\alpha/\pi$ for
$0\leq\alpha\leq\pi/2$, this implies
\[
 \cos\varphi(Tx)\geq c/(r+2) \geq c/(P+2).
\]
The subsequent incomplete excursion again consists of flat hits and continue as in (b) with adjusted polynomial.

Thus in (b) the denominator $|v_y|$ is uniformly positive, and in this case, it is at least $c_1(r+2)^{-2}$.

Combining the above cases proves that, on each matched retained piece,
\[
 d(F^{r+n}x_1,F^{r+n}x_2)
 \leq C\operatorname{poly}(P)\sqrt\varepsilon.
\]
In case same-cap complete return case, the stronger bound with $\varepsilon$ holds since the essential return is a shear. Note that the bound only holds for square root because we only have one full cross cap essential collision.

\subsubsection{From distance to length}

{For bounds on the curvature of genuine unstable intervals, see \rev{\cite{ChernovZhang2007}} and \textsection \rev{\ref{sec:essential-geometry}}. For notational ease, let $G$ denote a partial collision map ($F^n$ above). The distance-to-length argument below requires the following estimates for this partial map}
\begin{equation*}
    ||DG||+||D^2G|| \leq C \operatorname{poly}(P) \quad \text{ and } \quad |DG u| \geq \frac{c}{\operatorname{poly}(P)}.
\end{equation*}
The determinant formula for planar curvature therefore gives
\begin{equation} \label{eq:curvature-bound}
 |\kappa_{G(V)}|
 \leq\frac{\|D^2G\|+\|DG\|\,|\kappa|}{|DG\,u|^2}
 \leq C\operatorname{poly}(P).
\end{equation}
Note that this is only applied to the partial return map $G$ rather than deducing a bound for the full second derivative of a grazing line-circle map.

Let $[A,B]$ be the joint domain for the two graphs $f_1,f_2$, then
\[
 \begin{aligned}
 L(f_1)-L(f_2)&=\int_A^B(f_1'-f_2')H\,ds,\\
 H&=\frac{f_1'+f_2'}{\sqrt{1+(f_1')^2}+\sqrt{1+(f_2')^2}}.
 \end{aligned}
\]
Integration by parts removes the derivative from the small difference:
\[
 L(f_1)-L(f_2)=[(f_1-f_2)H]_A^B-\int_A^B(f_1-f_2)H'\,ds.
\]
We have $|H|\leq1$.  Bounded graph slopes and the curvature identity $|\kappa_{f_1}|=|f_1''|/(1+(f_1')^2)^{3/2}$ bound $H'$ by a polynomial in $P$ by equation \rev{\eqref{eq:curvature-bound}}. The coordinate domains have uniformly bounded lengths.  Consequently
\[
 |L(f_1)-L(f_2)|
 \leq\bigl(2\|H\|_\infty+(B-A)\|H'\|_\infty\bigr)
       \|f_1-f_2\|_\infty
 \leq C\operatorname{poly}(P)\sqrt\varepsilon.
\]
If the two graph domains differ, first compare on their overlap using above. The remaining endpoint pieces have lengths bounded by a constant times their coordinate lengths, hence satisfy the same polynomial bound. If the domains do not overlap, endpoint closeness makes both domains short, and that same bound applies directly.

Putting all the estimates together, we have shown that by splitting the sum at $m > P$ gives
\begin{equation*}
 |g_{t,W_1}(I_1)-g_{t,W_2}(I_2)|
 \leq C(1+P)^d\sqrt\varepsilon+C(P+1)e^{-hP}.
\end{equation*}
Taking $P \approx \frac{1}{2h} \log\frac1\epsilon$ gives
\begin{equation*}
   |g_{t,W_1}(I_1)-g_{t,W_2}(I_2)| \leq C_\beta \epsilon^\beta  
\end{equation*}
for any $\beta \in (0,1/2)$.

\subsubsection{What about cuts?}

In practice $W_1,W_2$ will meet singularity curves. We can't match the portions of $W_1,W_2$ near the cuts. We already know that the singularity curves are uniformly transverse to $W_1,W_2$ so these unmatched regions must be small. In particular, there is a $\kappa$ such that the length of each of the unmatched curves are at most $\epsilon/\kappa$ and $C\operatorname{poly}(P)\epsilon$ over all $P$. 

Let $J = \sum_{i=0}^k$ be the unmatched subarcs, then Lemma \rev{\ref{lem:source-holder-bound}} gives 
\begin{equation*}
    \sum_{i=0}^k g_{t,W}(J_i) \leq C \sum_{i=0}^k |J|^{1/2} \leq C k \sqrt{\epsilon} \leq C \operatorname{poly}(P) \sqrt{\epsilon}.
\end{equation*}

\subsubsection{Replacing intervals with test functions}

Let $\iota_i(s)=(s,f_i(s))$, and regard the two source measures as
measures $\mu_i$ on $[A,B]$ by setting $\mu_i(E)=g_{t,W_i}(\iota_i(E))$.  Define
\[
 D(s)=\mu_1([A,s])-\mu_2([A,s]).
\]
Applying the above bounds for matched and unmatched intervals gives $\|D\|_\infty\leq C_\beta\varepsilon^\beta$. 

For a Lipschitz function $\psi:[A,B]\to\mathbb R$, absolute continuity gives $\psi(s)=\psi(B)-\int_s^B\psi'(u)\,du$.
Integrating against $\mu_i$ and applying Fubini yields
\[
 \int\psi\,d\mu_i
 =\psi(B)\mu_i([A,B])
  -\int_A^B\psi'(u)\mu_i([A,u])\,du.
\]
Fubini is legitimate because the measures are finite and $\psi'$ is bounded.  Subtracting the two identities gives
\[
 \int\psi\,d(\mu_1-\mu_2)
 =\psi(B)D(B)-\int_A^B\psi'(u)D(u)\,du,
\]
and consequently
\[
 \left|\int\psi\,d(\mu_1-\mu_2)\right|
 \leq C_\beta\varepsilon^\beta
       \bigl(\|\psi\|_\infty+(B-A)\operatorname{Lip}(\psi)\bigr).
\]

For a test function $a$ on $W_1$, set $\psi=a\circ\iota_1$ and define
its coordinate transport by $a_{\mathrm{coord}}\circ\iota_2=\psi$.
Since $|f'_1|\leq M$ (for some $M$), then
\[
 \|\psi\|_\infty=\|a\|_{\infty,W_1},
 \qquad
 \operatorname{Lip}(\psi)
 \leq\sqrt{1+M^2}\operatorname{Lip}_{W_1}(a).
\]
The first equality is exact because $\iota_1$ is a bijection.  The
second follows by bounding the arclength between $\iota_1(s)$ and
$\iota_1(u)$ by $\sqrt{1+M^2}|s-u|$.  Since $B-A$ and the graph slopes
are uniformly bounded, this proves
\begin{equation}\label{eq:forcing-transverse-test}
 \left|\int_{W_1}a\,dg_{t,W_1}
       -\int_{W_2}a_{\mathrm{coord}}\,dg_{t,W_2}\right|
 \leq C_\beta\varepsilon^\beta\|a\|_{\mathrm{Lip}(W_1)}.
\end{equation}
\end{proof}

\section{{Transverse continuity of the reference measures}}
\label{sec:transverse-continuity}

The aim of this section is to prove that for two close unstable leaves, $\Gamma_t'/D_t$ must also be close.

\begin{proposition}
    \label{prop:transverse}
Let $W_1,W_2$ be $C^1$-$\epsilon$ close genuine unstable intervals over a common coordinate interval, of the same present section type, with the strip between them inside the same present cell. Let $a_{\rm coord}$ be the function on $W_2$ obtained from $a$ by the common graph coordinate. There is $\eta_0>0$ such that, uniformly as $t\rightarrow h$,
\[
 \frac{|\Gamma'_{t,W_1}(a)-\Gamma'_{t,W_2}(a_{\rm coord})|}{\mathsf D_t}
 \le C\epsilon^{\eta_0}\|a\|_{\rm Lip}.
\]
A more precise bound is given in \rev{\eqref{eq:prelimit-transverse-audited}}.
\end{proposition}

Here $\|a\|_{\rm Lip}=\|a\|_\infty+\operatorname{Lip}(a)$. The proof has three parts: construct a finite matching, locate every failed connector, and sum the resulting errors. The comparison uses finite cone curves. Stable-holonomy invariance for the limiting measures is proved later. For $j$ returns, $\mathcal P_j(W)$ denotes the regular histories meeting $W$. Their critical weights sum to at most $C\mathcal B_j$.

\subsection{The matching} \label{sec:matching}

In a system with no singularities and stable manifolds everywhere we would build the matching using the local product structure. It turns out to be enough to build the matching using finite stable cones. We use the analogous finite matching construction of \rev{\cite{BaladiDemers2020}}, with time reversed. Fix two $C^1$-$\varepsilon$ close genuine unstable curves $W_1,W_2$ in a common present essential cell, and a time $n$. 

Let $U_1 = T^nW_1$ and $U_2=T^nW_2$ follow the same branch of $T^n$. Where possible, we connect $U_1$ and $U_2$ by curves lying in the stable cone. In particular, Lemma \rev{\ref{lem:cone-lemma}} proves the stable cone is backwards invariant and so pulling back the stable cone curve remains in the stable cone. Pulling back to time zero gives the matching between $W_1,W_2$. There is an interval in both $U_1$ and $U_2$ which is matched. We'll later bound the measure of non matched intervals in each $P$.

Take an element $P \in \mathcal{A}^n$ so that $T^{-n}|_{T^nP} = F^{-N}|_{F^nP}$ and consider the potentially empty intervals (Proposition \rev{\ref{prop:curve-geometry}}) $I_{j,P} = W_j \cap P$ ($j=1,2$) and $U_{j,P}=T^nI_{i,P}$. Reversing time and applying Proposition \rev{\ref{prop:curve-geometry}} to $F^{-N}$ tells us that any stable cone curve connecting $U_{1,P}$ and $U_{2,P}$ must be one interval with every point having the same physical history, call the history $C_0,C_1,\dots,C_N$. Letting $\gamma$ be the connector, we need to check that $\gamma \subset Y_0 \cap F^{N}Y_0$ to deduce that $\gamma \subset T^nP$, $F^{-N}\gamma \in P$ and so we can apply Lemma \rev{\ref{lem:cone-lemma}}. For the essential collisions in between, it is automatic since they are determined by the physical history. To deduce, $\gamma \in F^{-N}P$, if $C_1\neq C_0$ then every point in $F^{-N}\gamma$ is a last cap collision. If $C_1=C_0$, then since the endpoints of $F^{-N}\gamma$ belong to $P$ and the connector is an increasing graph then the $F^{-N}\gamma \subset P$. To show $\gamma \subset Y_0$ we can argue analogously considering $C_{N-1}$ and $C_N$.

Moreover, by Lemma \rev{\ref{lem:cone-lemma}}, for $0\leq j \leq n$
\begin{equation} \label{eq:c0bound}
    d_{C^0}(T^jI_{1,P},T^jI_{2,P}) \leq C \epsilon \Lambda^{-j}.
\end{equation}

\subsection{Finite-history tangent comparison}
\label{subsec:tangent-comparison}

In this section we show that an analogous bound to equation \rev{\eqref{eq:c0bound}} also holds for the $C^1$ distance. We adapt the slope comparison in \rev{\cite{ChernovZhang2007}}.

Let $x_j,\bar x_j$ be paired points from the finite matching of \S\ref{sec:matching}, and let $v_j,\bar v_j$ denote the slopes of their genuine unstable curves. Put
\[
 \delta_j=d(x_j,\bar x_j),\qquad
 \gamma_j=|v_j-\bar v_j|.
\]
By the finite matching,
$\delta_j\le C\varepsilon\Lambda^{-j}$, and
$\gamma_0\le C\varepsilon$.

The calculation in \rev{\cite[(7.7)--(7.8)]{ChernovZhang2007}} gives, along corresponding regular histories,
\[
 \gamma_{j+1}
 \le u_j\gamma_j+C(\delta_j+\delta_{j+1}),
 \qquad
 \prod_{i=k}^{l-1}u_i
 \le C\Lambda^{-(l-k)}.
\]
Here the product estimate follows from the uniform expansion bounds
\rev{\cite[(3.11)--(3.14)]{ChernovZhang2007}}.

Although Chernov--Zhang use this calculation for genuine stable holonomy, the recurrence itself uses only the common regular collision history and the hyperbolicity estimates. These hold for our finite matching by \rev{\S\ref{sec:matching}}. In particular, no infinite stable holonomy is required.

Iterating the recurrence therefore gives
\[
 \begin{aligned}
 \gamma_j
 &\le C\Lambda^{-j}\gamma_0
   +C\sum_{\ell=0}^{j-1}
     \Lambda^{-(j-\ell-1)}
     (\delta_\ell+\delta_{\ell+1})\\
 &\le C(j+1)\varepsilon\Lambda^{-j}.
 \end{aligned}
\]
Uniform bounded curvature of genuine unstable curves converts this pointwise slope estimate into the common-coordinate graph estimate
\[
 d_{C^1}(U_{1,j},U_{2,j})
 \le C(j+1)\varepsilon\Lambda^{-j}.
\]

\subsection{Treating unmatched pieces}
\label{subsec:unmatched-pieces}

\begin{proposition}
\label{prop:finite-connector}
    Let $\gamma$ be a half-open finite stable-cone curve starting at $x$, obtained by pulling back a terminal positive-slope graph through a complete regular physical word for $n$ essential  returns. 
    Suppose that $|\gamma|\leq\varepsilon_0$. Then, for
    $0\leq j\leq n$, its regular images satisfy
    \begin{equation}\label{eq:one-connector-contraction}
    |T^j\gamma|\leq A\Lambda^{-j}\varepsilon_0,
    \end{equation}
    where $A$ is independent of the physical return lengths and of $n$.

    Suppose the curve stops at a genuine word or section boundary,
    not at an artificial cutoff (such as an endpoint of the available initial coordinate domain) or a prescribed other unstable interval. Suppose also that the obstruction is not an initial section boundary. Then there is an essential time $0\leq k\leq n$ at which the one-sided endpoint $z_k$ of $T^k\gamma$ belongs to $\mathcal{S}_1^{new}$. In particular,
    \begin{equation}\label{eq:first-boundary-distance}
     d(T^kx,\mathcal{S}_1^{new})
     \leq d(T^kx,z_k)\leq A\Lambda^{-k}\varepsilon_0.
    \end{equation}
\end{proposition}

\begin{proof}
    Taking an exhaustion by compact subarcs of $\gamma$, equation \rev{\eqref{eq:one-connector-contraction}} follows from the backwards invariance of the stable cone and forward contraction given in Lemma \rev{\ref{lem:cone-lemma}}.

    Let $\gamma = [x,z_0)$ where $z_0$ is the omitted endpoint of $\gamma$ and define $z_j$ to be the omitted endpoint of $T^j\gamma$. We show that for some $k$, $z_k\in S_1^{new}$. By the assumptions on $\gamma$ there must be some $k \in \{0,\dots,n\}$ such that $z_k$ lies in a boundary component, let $j$ be the smallest such $k$. There are two possibilities, either the boundary component is caused by a change in future collision, then $z_j \in S_1^{new}$ and we are done. Otherwise, $z_j$ is on a boundary that is caused by a change of previous collision. We know then that $j>0$ by the assumption that the obstruction is not an initial section boundary. Furthermore, $z_{j-1}$ must be a boundary collision since $T$ maps interior points to interior points. This contradicts the minimality of $j$.
    

To conclude,
\[
 d(T^kx,\mathcal S_1^{\rm new})
 \leq d(T^kx,z_k)
 \leq |T^k\gamma|
 \leq A\Lambda^{-k}\varepsilon_0.
\]

\end{proof}

By uniform transversality of the stable and unstable cones, 
a finite stable connector starting on $W_1$ must intersect 
$W_2$ within length $C\varepsilon$ unless it encounters 
an obstruction. If the connector reaches an endpoint of 
the common coordinate interval, then its starting point 
lies within $C\varepsilon$ of an endpoint of $W_1$. Otherwise, since the connector remains between the two 
unstable curves until they are matched. Applying \rev{Proposition} \rev{\ref{prop:finite-connector}}, there exists $0\leq j\leq n$ such that
\[
    d(T^jx,S^+)\leq C\varepsilon\Lambda^{-j}.
\]
The same argument applies to connectors starting on $W_2$.

Including the initial endpoint obstructions at time $j=0$, 
all unmatched points assigned to time $j$ and prefix $P$ 
are therefore contained in
\begin{equation}
\label{eq:unmatched-envelope}
    T^{-j}E_{C\varepsilon\Lambda^{-j}}(U_P),
    \qquad U_P=T^j(W_i\cap P),
    \qquad P\in\Pp_j(W_i),
\end{equation}
where the inverse is taken along the branch corresponding 
to $P$.

Importantly, this set is independent of the terminal 
matching time $n$. Thus, although the matchings constructed 
for different terminal times need not agree, we can control 
their unmatched contributions using the same cut 
neighbourhood for each obstruction time and prefix.

\subsection{Proof of Proposition \rev{\ref{prop:transverse}}}

\begin{proof}[Proof of Proposition \rev{\ref{prop:transverse}}]
    Fix $C^1$-$\epsilon$ close unstable intervals $W_1,W_2$ over a common coordinate domain which satisfy the hypothesis of the proposition. Recall $a:W_1\rightarrow \mathbb{R}$ and $a_{coord}:W_2 \rightarrow \mathbb{R}$ such that $a_{coord}(s,f_2(s)) = a(s,f_1(s))$. 

    By decomposing according to essential returns we have the identity,
    \begin{equation*}
        \Gamma_t' = \sum_{n\geq 0} \mathcal{L}_t^n g_t.
    \end{equation*}

    Fix one of the initial curves, denoted by $W$. For each terminal horizon $n$, the unmatched points arise either because a connector stops at a genuine boundary of its history, or because it reaches an endpoint of the available initial coordinate domain. The latter points are included in the initial endpoint strips, with obstruction time $0$. 

\subsubsection{Unmatched bound} \label{subsub:unmatched-mass}
Let $A_{n,j,P}\subset W\cap P$ be the set of unmatched points for the $n$-horizon matching assigned to obstruction time $j\leq n$ and regular $j$-return prefix $P\in\Pp_j(W)$. Thus $P$ records the first $j$ essential returns, not necessarily the full $n$-return history used in the matching. 

Set
 \begin{align*}
 U_P&=T^j(W\cap P),\\
 E_{j,P}&=E_{C\varepsilon\Lambda^{-j}}(U_P),\\
 w_{t,P}&=e^{-t\RR_j(P)}.
 \end{align*}
Equation \rev{\eqref{eq:unmatched-envelope}} says
\begin{equation}
 T^j A_{n,j,P}\subset E_{j,P}.
\end{equation}
Notice that both $U_P$ and $E_{j,P}$ are independent of $n$. Although the matching may change with $n$, each unmatched point is covered by at least one of these prefix envelopes. 

We estimate the contribution of one assigned set. By the composition identity $\mathcal{L}_t^n=\mathcal{L}_t^j \circ\mathcal{L}_t^{n-j}$,
\begin{align*}
 (\mathcal{L}_t^n g_t)_W(A_{n,j,P})
 &=w_{t,P}(\mathcal{L}_t^{n-j}g_t)_{U_P}(T^j A_{n,j,P})\\
 &\leq w_{t,P}(\mathcal{L}_t^{n-j}g_t)_{U_P}(E_{j,P}).
\end{align*}
We now sum over all terminal times, obstruction times and prefixes. Since every summand is nonnegative, Tonelli's theorem allows us to change orders of sums
\begin{align*}
 &\sum_{n\geq0}\sum_{j=0}^{n}\sum_{P\in\Pp_j(W)}       (\mathcal{L}_t^n g_t)_W(A_{n,j,P})\\
 &\quad\leq
   \sum_{n\geq0}\sum_{j=0}^{n}\sum_{P\in\Pp_j(W)}
     w_{t,P}(\mathcal{L}_t^{n-j}g_t)_{U_P}(E_{j,P})\\
 &\quad=
   \sum_{j\geq0}\sum_{P\in\Pp_j(W)}w_{t,P}
     \sum_{n=j}^{\infty}(\mathcal{L}_t^{n-j}g_t)_{U_P}(E_{j,P})\\
 &\quad=
   \sum_{j\geq0}\sum_{P\in\Pp_j(W)}w_{t,P}
     \sum_{m\geq0}(\mathcal{L}_t^m g_t)_{U_P}(E_{j,P})\\
 &\quad=
   \sum_{j\geq0}\sum_{P\in\Pp_j(W)}
     w_{t,P}\Gamma'_{t,U_P}(E_{j,P}).
\end{align*}
This is the main reason for locating the first obstruction rather
than estimating every terminal unmatched piece separately. A piece
which is unmatched because of an early cut may have a long image at time $n$. Nevertheless, all its later contributions can be bounded by the single measure $\Gamma'_{t,U_P}$ of its small envelope at time $j$. 

Apply \rev{the estimate in} \rev{\eqref{eq:cut-envelope-power}},
with $\rho=C\varepsilon\Lambda^{-j}$,
\begin{equation*}
 \frac{\Gamma'_{t,U_P}(E_{j,P})}{\mathsf D_t}
 \leq C\varepsilon^\eta\Lambda^{-\eta j}.
\end{equation*}
Thus, using the weighted prefix count,
\begin{align*}
 &\frac{1}{D_t}
   \sum_{j\geq0}\sum_{P\in\Pp_j(W)}
       w_{t,P}\Gamma'_{t,U_P}(E_{j,P})\\
 &\quad\leq C\varepsilon^\eta
     \sum_{j\geq0}\Lambda^{-\eta j}
       \sum_{P\in\Pp_j(W)}e^{-t\RR_j(P)}\\
 &\quad\leq C\varepsilon^\eta
     \sum_{j\geq0}\mathcal B_j\Lambda^{-\eta j}
 \leq C'\varepsilon^\eta.
\end{align*}
The last equation again uses \rev{Lemma} \rev{\ref{lem:weighted-return-count}}. The bound holds for either initial curve. Since the absolute values of the tests on both curves are bounded by $\|a\|_\infty$, the total normalized error in the integral comparison from the genuine unmatched pieces is at most
\begin{equation*}
 C\varepsilon^\eta\|a\|_\infty.
\end{equation*}

\subsubsection{Further trims}
\label{subsub:terminal-trims}
Fix a complete $n$-return history $Q\in\mathcal{A}^n$ with matched
pieces on both curves. To distinguish the matching from the
coordinate comparison, denote the matched initial intervals by
$I_{1,Q},I_{2,Q}$, and their terminal images by
\[
 V_{i,Q}=T^n I_{i,Q},\qquad i=1,2.
\]
The finite matching gives an order-preserving correspondence
$H_Q:V_{1,Q}\to V_{2,Q}$. 

The coordinate domains of the two raw graphs need not coincide.
Write them as $J_1=[\ell_1,r_1]$ and $J_2=[\ell_2,r_2]$, using endpoint limits when necessary. Equation \rev{\eqref{eq:c0bound}} gives
\[
 |\ell_1-\ell_2|+|r_1-r_2|
 \leq C\varepsilon\Lambda^{-n}.
\]
Since genuine unstable graphs have bounded slopes, restriction to
$J_1\cap J_2$ removes at most two endpoint pieces on each graph, with total length at most $C\varepsilon\Lambda^{-n}$. If the coordinate intersection is empty, the same endpoint bound controls the lengths of the two raw pieces, which are discarded.
We also make the fixed terminal physical-cell subdivisions of \textsection \rev{\ref{sec:partitions}}: the backward label is already fixed by $Q$, while discrepancies at the boundedly many new forward one-step cuts are confined, by the uniform transversality of \textsection \rev{\ref{subsec:newcuts}}, to strips of the same order of length. 
Remove the union of the differing coordinate strips from both graphs. The retained components are then pairs of graphs over identical coordinate intervals in the same present physical cell, as required to apply the results in \textsection \rev{\ref{subsec:source-continuity}}.
Denote a resulting pair by $U_{1,Q},U_{2,Q}$ with the extra component index suppressed. There are a uniformly bounded number of such pairs and trimmed strips per history by \rev{Proposition} \rev{\ref{prop:curve-geometry}}.

These artificial trims are different from genuine boundary failures. They are removed from already matched terminal intervals for the purpose of using common coordinates. Therefore we cannot use \rev{Proposition} \rev{\ref{prop:finite-connector}} 
to estimate them.

For a removed terminal subarc $J$ of length at most
$C\varepsilon\Lambda^{-n}$, Proposition \rev{\ref{prop:interval-mass-bound}} gives
\[
 \frac{g_{t,V_{i,Q}}(J)}{\mathsf D_t}
 \leq\frac{\Gamma'_{t,V_{i,Q}}(J)}{D_t}
 \leq C|J|^\alpha
 \leq C(\varepsilon\Lambda^{-n})^\alpha.
\]

Remember that we are considering $\sum_{n\geq 0} \mathcal{L}_t^n g_t$, analogously to \textsection \rev{\ref{subsub:unmatched-mass}} sum over $n$ and the finite number of trimmed strips to bound the contribution to $\Gamma_{t,W_1}'(a)/D_t$ by
\begin{align*}
 C\|a\|_\infty\sum_{n\geq0}\mathcal B_n
       (\varepsilon\Lambda^{-n})^\alpha
 &=C\|a\|_\infty\varepsilon^\alpha
       \sum_{n\geq0}\mathcal B_n\Lambda^{-\alpha n}\\
 &\leq C'\|a\|_\infty\varepsilon^\alpha.
\end{align*}
The same bound holds for $W_2$ and $a_{coord}$ (since $||a||_\infty=||a_{coord}||_\infty$).

\subsubsection{Completing the proof}
We can now compare the integrals, first on the graph coordinate matching of the terminal coordinate matched pieces $U_{i,Q}$ and then on the initial coordinate matched pieces $I_{i,Q}$. 

For a complete history $Q$, let $S_{i,Q}:V_{i,Q}\to I_{i,Q}$ denote the inverse branch of $T^n$ on the raw matched interval. Define
\[
 b_Q(z)=a(S_{1,Q}z),\qquad z\in V_{1,Q},
\]
and
\[
 c_Q(y)=a_{coord}(S_{2,Q}y),\qquad y\in V_{2,Q}.
\]
In particular these functions are defined on the coordinate matched subarcs. By definition, the contributions to the original integrals are
\[
 e^{-t\RR_n(Q)}\int_{U_{1,Q}} b_Q\,dg_{t,U_{1,Q}},
 \qquad
 e^{-t\RR_n(Q)}\int_{U_{2,Q}} c_Q\,dg_{t,U_{2,Q}}.
\]

Contraction of their inverse branches along unstable curves, Lemma \rev{\ref{lem:cone-lemma}}, gives
\[
 d_{I_{1,Q}}(S_{1,Q}z,S_{1,Q}z')
 \leq C\Lambda^{-n}d_{V_{1,Q}}(z,z'),
\]
where the distances along curves are arclength distances. The
bounded graph slopes give the corresponding comparison in graph
coordinates or the ambient chart metric. Hence
\[
 \operatorname{Lip}(b_Q)\leq C\Lambda^{-n}\operatorname{Lip}(a),
 \qquad \|b_Q\|_\infty\leq\|a\|_\infty.
\]
In particular, $\|b_Q\|_{\rm Lip}\leq C\|a\|_{\rm Lip}$, including
its restriction to $U_{1,Q}$. 


Let $\kappa_Q:U_{2,Q}\to U_{1,Q}$ be the terminal coordinate
identification, 
\[
\rev{\kappa_Q(s,f_{2,n}(s))=(s,f_{1,n}(s)).}
\]
 The test on the second graph required by \textsection \rev{\ref{subsec:source-continuity}} is $b_Q\circ\kappa_Q$. This is not necessarily the same as $c_Q$, since the coordinate identification at terminal time need not agree with the coordinate identification at time zero. 

The tangent comparison of \textsection \rev{\ref{subsec:tangent-comparison}} gives
\[
 d_{C^1}(U_{1,Q},U_{2,Q})
 \leq C(n+1)\varepsilon\Lambda^{-n}.
\]
Then by equation \rev{\eqref{eq:forcing-transverse-test}}, with any fixed $0<\beta<1/2$,
\begin{align*}
 &\left|\int_{U_{1,Q}} b_Q\,dg_{t,U_{1,Q}}
        -\int_{U_{2,Q}} b_Q\circ\kappa_Q\,dg_{t,U_{2,Q}}\right|\\
 &\qquad\leq C\|b_Q\|_{\rm Lip}
       \bigl((n+1)\varepsilon\Lambda^{-n}\bigr)^\beta\\
 &\qquad\leq C\|a\|_{\rm Lip}\varepsilon^\beta
       (n+1)^\beta\Lambda^{-\beta n}.
\end{align*}
The $n=0$ comparison is directly equation \rev{\eqref{eq:forcing-transverse-test}}.

Multiplying by the common weight and summing over the histories,
the finite number of retained components and all terminal horizons gives the {unnormalized} matched source error
\[
 C\|a\|_{\rm Lip}\varepsilon^\beta
   \sum_{n\geq0}\mathcal B_n(n+1)^\beta\Lambda^{-\beta n}
 \leq C'\|a\|_{\rm Lip}\varepsilon^\beta.
\]
After division by $\mathsf D_t$, the normalized contribution of this error is at most $C\|a\|_{\rm Lip}\varepsilon^\beta/\mathsf D_t$. The division occurs only here because \rev{\eqref{eq:forcing-transverse-test}} compares the source measures without normalization.

It remains to replace $b_Q\circ\kappa_Q$ by the required test $c_Q$. We do this by a supremum-norm comparison, using the positional estimate for the two finite coordinate matchings. Fix $y\in U_{2,Q}$. Put
\[
 z=H_Q^{-1}y\in V_{1,Q},\qquad z^*=\kappa_Q y\in U_{1,Q}.
\]
The point $z$ is image of the initial coordinate matching of $y$ and $z^*$ is its terminal coordinate matching. They need not be equal. Moreover, $z$ may lie in a part of $V_{1,Q}$ removed in the trimming of \textsection \rev{\ref{subsub:terminal-trims}}. 

Write $x_1=S_{1,Q}z$ and $x_2=S_{2,Q}y$. These initial points are
paired by the finite matching. Then by \textsection \rev{\ref{sec:matching}},
\[
 d(x_1,x_2)\leq C\varepsilon,
 \qquad d(z,y)\leq C\varepsilon\Lambda^{-n}.
\]
Let $\pi_{21}:W_2\to W_1$ be the initial coordinate
identification. In particular, $a_{\rm coord} (x_2)=a(\pi_{21}x_2)$. The original graph slopes are
uniformly bounded, and $x_1$ and $\pi_{21}x_2$ lie on the same graph. Their horizontal separation is the horizontal separation between $x_1$ and $x_2$. Consequently,
\[
 d_{W_1}(x_1,\pi_{21}x_2)\leq C\varepsilon,
 \qquad
 |a(x_1)-a_{\rm coord}(x_2)|\leq C\varepsilon\operatorname{Lip}(a).
\]
Similarly, $z,z^*$ lie on the same terminal unstable graph. Since $z^*$ has the horizontal coordinate of $y$, their horizontal
separation is bounded by $d(z,y)$. The bounded slope of the terminal graph and the inverse contraction along that graph imply
\begin{align*}
 d_{V_{1,Q}}(z,z^*)&\leq C\varepsilon\Lambda^{-n},\\
 d_{I_{1,Q}}(S_{1,Q}z,S_{1,Q}z^*)&\leq C\varepsilon\Lambda^{-2n}.
\end{align*}
Combining these two comparisons gives
\begin{align*}
 |b_Q(\kappa_Q y)-c_Q(y)|
 &=|a(S_{1,Q}z^*)-a_{coord}(S_{2,Q}y)|\\
 &\leq |a(S_{1,Q}z^*)-a(x_1)|
      +|a(x_1)-a_{\rm coord}(x_2)|\\
 &\leq C\varepsilon\operatorname{Lip}(a)(1+\Lambda^{-2n})\\
 &\leq C'\varepsilon\operatorname{Lip}(a).
\end{align*}
Therefore the discrepancy is uniformly small. 

To sum the resulting error, positivity gives for each retained pair
\[
 \left|\int_{U_{2,Q}}(b_Q\circ\kappa_Q-c_Q)\,dg_{t,U_{2,Q}}\right|
 \leq C\varepsilon\operatorname{Lip}(a)g_{t,U_{2,Q}}(U_{2,Q}).
\]
Multiply by $e^{-t\RR_n(Q)}$ and sum over the matched components
and histories. For fixed $n$, these weighted masses are the
$(\mathcal{L}_t^n g_t)_{W_2}$-masses of disjoint initial coordinate matched pieces, so their sum is at most $(\mathcal{L}_t^n g_t)_{W_2}(W_2)$. Summing over $n$ and using the decomposition of $\Gamma_t'$, we get
\begin{align*}
 &C\varepsilon\operatorname{Lip}(a)\sum_{n\geq0}
        (\mathcal{L}_t^n g_t)_{W_2}(W_2)\\
 &\qquad=C\varepsilon\operatorname{Lip}(a)\Gamma'_{t,W_2}(W_2)
 \leq C\varepsilon\operatorname{Lip}(a)D_t.
\end{align*}
After normalization, the test transport error is therefore at most
$C\varepsilon\operatorname{Lip}(a)$. 

Finally, all pieces of $\sum_{n\geq0} \mathcal{L}_t^ng_t$ have been dealt with. The normalized errors are bounded by $C\|a\|_{\rm Lip} \varepsilon^\eta$ for genuine unmatched pieces, $C\|a\|_{\rm Lip} \varepsilon^\alpha$ for terminal trims,
$C\|a\|_{\rm Lip} \varepsilon^\beta/\mathsf D_t$ for the comparison of the matched source integrals, and $C\|a\|_{\rm Lip} \varepsilon$ for the change of coordinate matchings,
\begin{equation}\label{eq:prelimit-transverse-audited}
 \begin{split}
 \frac{\left|\Gamma'_{t,W_1}(a)-
        \Gamma'_{t,W_2}(a_{\rm coord})\right|}{\mathsf D_t}
 \leq C\|a\|_{\rm Lip}
 \left(\varepsilon^\eta+\varepsilon^\alpha+\varepsilon
       +\frac{\varepsilon^\beta}{ D_t}\right).
 \end{split}
\end{equation}

Since $D_t\to\infty$ as $t\rightarrow h$, we have $D_t\geq1$ for $t$ sufficiently close to $h$. Taking $\eta_0=\min\{\eta,\alpha,\beta,1\}>0$ and using $0<\varepsilon\leq1$, equation \rev{\eqref{eq:prelimit-transverse-audited}} implies
\[
 \frac{\left|\Gamma'_{t,W_1}(a)-
        \Gamma'_{t,W_2}(a_{\rm coord})\right|}{\mathsf D_t}
 \leq C\varepsilon^{\eta_0}\|a\|_{\rm Lip},
\]
uniformly as $t\rightarrow h$.
\end{proof}

Taking weak limits and using $\mathcal{B}_t/D_t \rightarrow 0$ gives
\begin{equation} \label{eq:limiting-transverse-comparison}
     \left|\int_{W_1}a\,d\mref_{W_1}
       -\int_{W_2}a_{\rm coord}\,d\mref_{W_2}\right|
 \leq C\epsilon^{\eta_0}\|a\|_{\rm Lip},
 \qquad\eta_0>0.
\end{equation}

\section{Constructing the common reference family}

\begin{proposition}\label{prop:common-family}
After passage to a sequence $t_i\rightarrow h$, the normalized families
\begin{equation*}
 \frac{\Gamma_{t_i,W}}{D_{t_i}}
 \quad\hbox{and}\quad
 \frac{\Gamma'_{t_i,W}}{D_{t_i}}
\end{equation*}
converge on every local genuine unstable arc to a restriction-consistent measurable family $\mref_W$ of finite nonnegative Borel measures. It has the uniform bound
\begin{equation*}
 \mref_W(I)\le C|I|^\alpha,
\end{equation*}
is nonzero on at least one genuine arc, and for any smooth return interval $I\subset W$ satisfies
\begin{equation}\label{eq:conformal-final}
 \mref_W(A)=e^{-h\RR(I)}\mref_{TI}(T A),\qquad A\subset I\subset W.
\end{equation}
\end{proposition}

\begin{proof}
    Let $\mathcal{J}$ be the set of intervals with rational endpoints. For $J \in \mathcal{J}$ let $W_J^u= \{W|_J \text{ : } W\in \mathcal{W}^u, \text{ } J \in int(dom(W))\}$ be the unstable curves with the same interval domain. Since $C^1(J)$ is separable then we can choose a countable dense family $W_J^{(1)}, W_J^{(2)}, \dots$ in $\mathcal{W}_J^u$.
    Then for a given $W$ we can choose a subsequence $t_j^{(1)}$ such that the measures $\frac{\Gamma_{t_j^{(1)},W^{(1)}}}{D_{t_j^{(1)}}}$ converge on $W^{(1)}$. Then pick a subsequence $t_j^{(2)}$ of $t_j^{(1)}$ such that the measures converge on $W^{(2)}$. Continue in such a manner to get a subsequence $t_i$ such that the measures converge on each $W^{(i)}$ and such that $W^{(i)}$ converge to $W$ and share the same coordinate domain. Then by Proposition \rev{\ref{prop:transverse}}, if $d_{C^1}(W,W^{(k)})< \epsilon$ then 
    \begin{equation*}
        \frac{|\Gamma'_{t_i,W}(W)-\Gamma'_{t_i,W^{(k)}}(W^{(k)})|}{D_{t_i}} \leq C \epsilon^{\eta_0} ||a||_{Lip}.
    \end{equation*}
    
    Moreover for $i,j$ large enough,
    \begin{align*}
        \left| \frac{\Gamma'_{t_i,W}(W)}{D_{t_i}} - \frac{\Gamma'_{t_j,W}(W)}{D_{t_j}}\right| & \leq \frac{|\Gamma'_{t_i,W}(W)-\Gamma'_{t_i,W^{(k)}}(W^{(k)})|}{D_{t_i}} + \left| \frac{\Gamma'_{t_i,W^{(k)}}(W^{(k)})}{D_{t_i}} - \frac{\Gamma'_{t_j,W^{(k)}}(W^{(k)})}{D_{t_j}}\right| \\ & \quad+ \frac{|\Gamma'_{t_j,W^{(k)}}(W^{(k)})-\Gamma'_{t_j,W}(W)|}{D_{t_j}} \\
         & \leq C \epsilon^{\eta_0} ||a||_{lip}.
    \end{align*}
    Since $\Gamma = \Gamma' + B$ and $B_t/{D_t}\rightarrow 0$ for all $W$ then the convergence holds for $\Gamma_{t_i,W}$ as well. Also $\Gamma_{t,J} = \Gamma_{t,W}|_J$. Therefore, by approximating Lipschitz functions by indicator functions $a = \sum_{k=1}^N a(x_j)\mathbbm{1}_{I_j}$ and applying the above convergence on each subinterval $I_j$ we have convergence for any Lipschitz test function. Additionally we have $\mref_J  = \mref_W|_J$.

    To check measurability. We have
    \begin{equation*}
        \lim_{i \rightarrow \infty} \frac{\int a d\Gamma_{t_i,\xi_Y^u(x)}}{D_{t_i}} = \int a d \mref_{\xi_Y^u(x)}
    \end{equation*}
    and the left hand side is a pointwise limit of measurable functions so the family $\mref_{\xi_Y^u(x)}$ is measurable.

    To see that there is at least one leaf $W_0$ with $\mref_{W_0}(W_0) >0$, start by considering a sequence $W_i$ of unstable arcs with
    \begin{equation*}
        \Gamma_{t_i,W_i}(W_i) > \frac34 D_{t_i}
    \end{equation*}
    which exist by definition of $D_t$ being a supremum.

    There is an element of the partition $\Qq$ of $Y$ with $W_i \subset P \in \Qq$ for some subsequence $i$. Then we can write
    \begin{equation*}
        W_i = \{(s,f_i(s)) \text{ : } s \in [a_i,b_i]\}.
    \end{equation*}
    Taking a convergent subsequence $a_i \rightarrow a$ and $b_i \rightarrow b$ with $b-a>l>0$ (using Proposition \ref{prop:interval-mass-bound}). Let $J \in [a+2\delta,b-2\delta]$ be a common interval in $[a_i,b_i)$ for sufficiently large $i$ in the subsequence.

    Using the uniform curvature bound for unstable intervals and Arzel\'a-Ascoli then there is a subsequence $W_i$ which is $C^1$ Cauchy on $J$. 
    
    Let $W_i|_J$ be the restriction of $W_i$ to the image of $J$. Using the fact that unstable arcs have bounded slope then $W_i|_J$ discards at most $C_1\delta$ from each end. Using Proposition \rev{\ref{prop:interval-mass-bound}}, for $\delta$ small enough
    \begin{equation*}
        \frac{\Gamma'_{t_i,W_i}(W_i\setminus W_i|_J)}{D_{t_i}} \leq C' \delta^\alpha < 1/6.
    \end{equation*}
    
    Putting this together
    \begin{align*}
        \Gamma_{t_i,W_i}(W_i) & > \frac34 D_{t_i} \\
        \Gamma_{t_i,W_i}'(W_i) & = \Gamma_{t_i,W_i}(W_i) - B_{t_i,W_i}(W_i) > \frac23 D_{t_i},
    \end{align*}
    as $B_{t_i,W_i}(W_i)$ is bounded.
    Furthermore, 
    \begin{align*}
        \Gamma'_{t_i,W_i}(W_i|_J) & > \frac23 D_{t_i} - \frac16 D_{t_i}.
    \end{align*}

    Fix some large $i_0$, for sufficiently large $i$ and $\epsilon$ small, Proposition \rev{\ref{prop:transverse}} with $a=1$ gives
    \begin{equation*}
        \frac{\Gamma'_{t_i,W_{i_0}}(W_{i_0}|_J)}{D_{t_i}} \geq \frac{\Gamma'_{t_i,W_{i}}(W_{i}|_J)}{D_{t_i}} - C\epsilon^{\eta_0} > \frac12 - \frac14 = \frac14.
    \end{equation*}
    Then $\mref_{W_{i_0}|_J}(W_{i_0}|_J) > 1/4$.

    The last part to show is conformality. Restrict to a smooth return arc $I \cap W$ (so each point of $I$ has the same return time $r$). Then 
    \begin{equation*}
        \Gamma_{t,W}|_I = B_{t,W}|_I + e^{-tr}(T|_I)_*^{-1}\Gamma_{t,TI}.
    \end{equation*}
    Dividing by $D_t$ and taking limits as $t_i\rightarrow h$ testing on compact subintervals of $A$. Moreover, monontone exhaustion of $A$ by such intervals and the remark below Proposition \rev{\ref{prop:interval-mass-bound}} that $\mref(\{x\}) = 0$ for the countably many such cut points finishes the proof.
\end{proof}

\section{Stable manifolds and holonomy of reference measures}

This section shows the required holonomy property for the family $\mref_W$. We start with a result about the $\mref_W$ measure of the existence of stable manifolds of given sizes.

\begin{proposition} \label{prop:positive-stable-radius}
    For every genuine unstable interval $W$, positive stable radius holds at $\mref_W$-almost every point. On a compact interior subinterval carrying positive reference mass, there is a compact positive-mass subset with a common positive stable radius.
\end{proposition}

\begin{proof}
        We'll initially work with finite cones showing most points in $W$ have positive length finite cones. Then using the recap of \rev{\cite[\S5]{ChernovZhang2007}} found in \textsection \rev{\ref{sec:unstable-manifolds}} above we turn the finite cones into genuine stable manifolds.  
    
    From \textsection \rev{\ref{sec:transverse-continuity}} a finite stable cone at $x$ is obstructed before reaching length $\epsilon$ if 
    \begin{itemize}
        \item $x$ hits initial section boundary
        \item at some future time $d(T^kx,\mathcal{S}_1^{new}) \leq A\epsilon \Lambda^{-k}$.
    \end{itemize}

    Consider an unstable interval $W$ which is at least $\delta_0>0$ from a section boundary. Cut $W$ into pieces according to the first $j$ returns so that on each piece $T^j$ follows one fixed sequence of smooth branches ($I \in \mathcal{A}^j \cap W$). Take the piece on $W$ containing $x$, apply $T^j$ and let $U_j(x)$ be the resulting piece. Fix $1 < \lambda < \Lambda$ and let
    \begin{equation*}
        K_\delta(W) = \{x \in W \text{ : } T^jx \notin E_{\delta\lambda^{-j}}(U_j(x)) \text{ for every } j\geq 0\}.
    \end{equation*}
    Then $K_\delta(W)$ consists of points whose $j$-th image avoids a neighbourhood of the cuts.

    Choose $\epsilon = c \min\{\delta_0,\delta\}$ where $c$ is chosen so that $\epsilon < \frac{\delta_0}2$ and $A\epsilon < \frac\delta2$.

    Consider $x \in K_\delta(W)$. Fix some large $N$ and  a maximal $\gamma_N$ as in \rev{Proposition} \rev{\ref{prop:finite-connector}} from pulling back $N$ times. In particular, $\gamma_N$ extends in both directions from $x$ until it is cut reaching a section boundary/singularity curve. If the radius of $\gamma_N$ was less than $\epsilon$ then, as $x$ is at least $\delta_0$ from the section boundary we must have some $k<N$ such that
    \begin{equation*}
        d(T^kx,S_1^{new}) \leq A \epsilon \Lambda^{-k} \leq \frac12 \delta \lambda^{-k}.
    \end{equation*}
    This contradicts that $x \in K_\delta(W)$. 

    Using \rev{\cite[\S5]{ChernovZhang2007}} (above in \textsection \rev{\ref{sec:unstable-manifolds}}) we can take a limiting cone to recover a genuine $C^2$ stable manifold. This proves that for any $x \in K_\delta(W)$ we have $r_{loc}^s(x) \geq \epsilon$. 

    Now to show that this has positive measure with respect to $\mref_W$. Let $B_j(\delta) = \{x\in W \text{ : } T^jx \in E_{\delta\lambda^{-j}}(U_j(x))\}$ so that $W\setminus K_\delta(W) \subset \bigcup_{j\geq0}B_j(\delta)$. 
    Also let $I \subset W$ be a complete regular $j$-return history meeting $W$ and let $r = \RR_j(I)$. Then by Proposition \ref{prop:common-family}
    \begin{equation*}
        \mref_W(I \cap T^{-j}E_{\delta\lambda^{-j}}(T^jI)) = e^{-hr}\mref_{T^jI}(E_{\delta\lambda^{-j}}(T^jI)).
    \end{equation*}
    By equation \rev{\eqref{eq:cut-envelope-power}}
    \begin{equation*}
        \mref_{T^jI}(E_{\delta\lambda^{-j}}(T^jI)) \leq C (\delta \lambda^{-j})^\eta.
    \end{equation*}
    Therefore,
    \begin{equation*}
        \mref_W(I \cap B_j(\delta)) \leq C e^{-hr} \delta^\eta \lambda^{-j\eta}.
    \end{equation*}
    Summing over the possible $I$s and $j\geq0$
    \begin{align*}
        \mref_W(W\setminus K_\delta(W)) & \leq \sum_{j\geq0} \sum_{I\in\mathcal{A}^j} C e^{-h\RR_j(I)}\delta^\eta \lambda^{-j\eta} \\ & = C \delta^\eta \sum_{j\geq0} \mathcal{B}_j \lambda^{-j\eta} \\
        & < CM\delta^\eta.
    \end{align*}
    Here we have used Lemma \rev{\ref{lem:weighted-return-count}}.

    Assuming $\mref_W(W)>0$, for $\delta>0$ small enough
    \begin{equation*}
        \mref_W(K_\delta(W)) \geq \mref_W(W) - CM\delta^\eta > \frac12 \mref_W(W) > 0.
    \end{equation*}
    In particular, $\mref_W(W\setminus K_\delta(W)) \rightarrow 0$ so $\mref_W(\{x \in W \text{ : } r_{loc}^s(x) = 0\}) = 0$. 
    Additionally, there is a compact $K$ with $K \subset K_\delta(W)$ and $\mref_W(K)>0$ (as $\mref_W$ is Borel).

    We earlier assumed that $W$ is $\delta_0$ from a section boundary. By taking countable compact exhaustion and that the endpoints have zero mass to extend the above to every local unstable interval.
\end{proof}

We are ready to show that the family $\mref_W$ have the right scaling under holonomy.

\begin{proposition} \label{prop:reference-holonomy}
For the common family in Proposition~\ref{prop:common-family}, let $K_1\subset W_1$ and $K_2\subset W_2$ be compact Cantor transversals joined by true stable segments in a geometric
rectangle.  Write $H:K_1\to K_2$ for the holonomy.  The stable segments have uniformly bounded length and the paired points have the same future $T$-history, hence the same physical accumulated return times. Then
\begin{equation}\label{eq:exact-holonomy-measures}
 H_*\bigl(\mref_{W_1}|_{K_1}\bigr)=\mref_{W_2}|_{K_2}.
\end{equation}
\end{proposition}

\begin{proof}

Let $E\subset K_1$ be a set of points with genuine stable matches
$H(x)\in K_2\subset W_2$. Fix a regular $n$-return history $P$ and
consider the sets
\[
    T^n(E\cap P)\quad\text{and}\quad T^n(H(E\cap P)).
\]
Match these sets by stable cone curves, as in \rev{Section~\ref{sec:matching}}. In the gaps
between genuine stable curves, interpolate within the stable cone.
Denote the resulting matched intervals by $V_{1,P}$ and $V_{2,P}$, and
let $h_P:V_{1,P}\to V_{2,P}$ be the order-preserving matching. Since
we have retained the genuine stable curves through points of $E$,
\[
    h_P(T^n x)=T^nH(x)\qquad\text{for all }x\in E\cap P.
\]

The endpoints of $V_{1,P}$ and $V_{2,P}$ may have different horizontal
coordinates, since the intervals are matched along stable curves rather
than by their horizontal graph coordinates. Write
\[
    J_1=[a_1,b_1],\qquad J_2=[a_2,b_2]
\]
for their respective graph-coordinate domains, and let
\[
    J_P=J_1\cap J_2
       =[\max\{a_1,a_2\},\min\{b_1,b_2\}],
\]
where the intersection is understood to be empty if the left endpoint
exceeds the right endpoint. Let $U_{i,P}\subset V_{i,P}$, $i=1,2$, be
the corresponding portions with graph-coordinate domain $J_P$.
Define $\kappa_P:U_{2,P}\to U_{1,P}$ by matching points with the same
horizontal graph coordinate.

We now estimate the lengths of the pieces removed in passing from
$V_{i,P}$ to $U_{i,P}$. The corresponding endpoints of $V_{1,P}$ and
$V_{2,P}$ are matched along stable curves and hence are at distance at
most $C\Lambda^{-n}$. In the common graph chart this gives
\[
    |a_1-a_2|\le C\Lambda^{-n},
    \qquad |b_1-b_2|\le C\Lambda^{-n}.
\]
Since the unstable slopes are uniformly bounded, horizontal coordinate
length and arclength are uniformly comparable. Consequently, writing
$|I|$ for arclength, we have, for $i=1,2$,
\[
    |V_{i,P}\setminus U_{i,P}|
    \le C\bigl(|a_1-a_2|+|b_1-b_2|\bigr)
    \le C\Lambda^{-n}.
\]

To apply \rev{Proposition~\ref{prop:transverse}}, the matched intervals must also lie in the
same present physical cell. By the definition of the partition, this
requires looking one step into the future. Thus we also cut the
intervals at the forward terminal physical-cell boundaries. The
backward terminal label is already determined by $P$. By the bounded
number of such cuts and their transversality to the unstable graphs,
the additional coordinate strips on which the physical-cell labels
disagree have length at most $C\Lambda^{-n}$ each. Remove these strips
from both graphs and restrict $k_P$ to the remaining common coordinate
components. We continue to write $U_{i,P}$ for the retained portions.
In particular, the discarded set
\[
    D_{i,P}:=V_{i,P}\setminus U_{i,P}
\]
is a union of a uniformly bounded number of intervals, each of length
at most $C\Lambda^{-n}$. Notice that the retained portions need not be
matched to one another by $h_P$; the new matching is by horizontal
coordinate.

By the interval bound (applied separately to each discarded interval),
\[
    \mref_{V_{i,P}}(D_{i,P})\le C\Lambda^{-\alpha n}.
\]
Let $T^n|_P$ denote the corresponding regular branch on $W_i$ when
applied to the $i$th interval. By conformality and the fact that the
accumulated physical return time $\mathcal R_n(P)$ is constant on this
history,
\begin{align*}
    \mref_{W_i}\bigl((T^n|_P)^{-1}D_{i,P}\bigr)
    &=e^{-h\mathcal R_n(P)}\mref_{V_{i,P}}(D_{i,P})\\
    &\le C e^{-h\mathcal R_n(P)}\Lambda^{-\alpha n}.
\end{align*}
Summing over all regular $n$-return histories $P$ gives, for each
$i=1,2$,
\begin{equation}\label{eq:holonomy-trim-error}
\begin{aligned}
    \sum_P e^{-h\mathcal R_n(P)}
        \mref_{V_{i,P}}(V_{i,P}\setminus U_{i,P})
    &\le C\Lambda^{-\alpha n}\sum_P e^{-h\mathcal R_n(P)}\\
    &\le C B_n\Lambda^{-\alpha n}.
\end{aligned}
\end{equation}
Since $B_n=e^{o(n)}$ and $\Lambda>1$, this tends to zero as
$n\to\infty$. Any point of the genuine transversal which is removed
by the trimming is accounted for by this estimate. The unmatched
pieces outside the original spans do not contain points of the
prescribed transversals, since the original matching $h_P$ contains
their genuine stable connections.


The aim is to apply the above matching with equation \rev{\eqref{eq:limiting-transverse-comparison}}. Fix a compact $E \subset K_1$ and choose an open $K \subset O$ in $W_1$ and fixed Lipschitz funcion $0\leq \phi \leq 1$ which is one on $E$ and supported in $O$. Define $a_P(z) = \phi(T^{-n}z)$ on $V_{1,P}$. Put $\phi_n = \phi$ on $T^{-n}U_{1,P}$ and zero elsewhere. Then define
\begin{equation*}
    \tilde{\phi}_n(T^{-n}y) = a_P(h_P^{-1}y) \quad\quad y \in U_{2,P}
\end{equation*}
and zero elsewhere. Take $x \in E$, if $T^nH(x)$ isn't trimmed then $h_P(T^nx) = T^nH(x)$ and $\tilde{\phi}(H(x)) = a_P(T^nx) = \phi(x) = 1$. Moreover, the mass of the trimmed part is bounded above to give
\begin{equation}
    \mref_{W_2}(HE) \leq \int \tilde{\phi}_nd\mref_{W_2} + C \mathcal{B}_n \Lambda^{-\alpha n}, \quad \quad \int \phi_n d\mref_{W_1} \leq \mref_{W_1}(O).
\end{equation}

Let $b_P = a_P \circ \kappa_P$. We want to compare, 
\begin{equation*}
    \int_{U_{1,P}}a_Pd\mref_{V_{1,P}} - \int_{U_{2,P}} a_P \circ h_P^{-1} d\mref_{V_{2,P}}
\end{equation*}
but Proposition \rev{\ref{prop:transverse}} compares integrals with respect to $a_P$ and $b_P$. By \textsection \rev{\ref{subsec:tangent-comparison}} we have that $d_{C^1}(U_{1,P},U_{2,P}) \leq C(n+1)\Lambda^{-n}$. Using the unstable contraction, $||a_P||_{Lip}\leq C||\phi||_{Lip}$ and equation \rev{\eqref{eq:limiting-transverse-comparison}} gives
\begin{equation*}
    \left|\int_{U_{1,P}}a_Pd\mref_{V_{1,P}} - \int_{U_{2,P}} b_P  d\mref_{V_{2,p}} \right| \leq C ||\phi||_{Lip}((n+1)\Lambda^{-n})^{\eta_0}.
\end{equation*}

Now to relate this back to the quantity we care about. For $y \in U_{2,P}$, let $z = h_P^{-1}y \in V_{1,P}$ and $x = \kappa_P(y)$. Since $x$ and $y$ have the same horizontal coordinate and $V_{1,P}$ has uniformly bounded slope then the connector length estimate gives $d_{V_{1,P}}(x,z)\leq C \Lambda^{-n}$. Moreover since $x,z \in V_{1,P}$ then $d_{W_1}(T^{-n}x,T^{-n}z) \leq C \Lambda^{-2n}$. Consequently,
\begin{equation*}
    |b_P(y) - \tilde{\phi}_n(T^{-n}y)| \leq C ||\phi||_{Lip}\Lambda^{-2n}.
\end{equation*}
Summing over the return histories $P$ and using the conformality of $\mref_{U_{2,P}}$
\begin{equation*}
    \sum_{P} e^{-h\RR_n(P)}\int_{U_{2,P}} |b_P(y) - \tilde{\phi}_n(T^{-n}y)|d\mref_{U_{2,P}}(y) \leq C||\phi||_{Lip}\Lambda^{-2n} \mref_{W_2}(W_2).
\end{equation*}

To conclude,
\begin{align*}
    \mref_{W_2}(HE) & \leq \int \tilde{\phi}_n d\mref_{W_2} + C\mathcal{B}_n\Lambda^{-\alpha n} \\ 
    & \leq \sum_{P} e^{-h\RR_n(P)}\int_{U_{2,P}} b_P d\mref_{U_{2,P}} + C||\phi||_{Lip}\Lambda^{-2n} \mref_{W_2}(W_2) + C\mathcal{B}_n\Lambda^{-\alpha n}
    \\
    & \leq \sum_{P} e^{-h\RR_n(P)}\int_{U_{1,P}} a_P d\mref_{U_{1,P}} + C||\phi||_{Lip}\Lambda^{-2n} \mref_{W_2}(W_2) + C\mathcal{B}_n\Lambda^{-\alpha n} \\
    & \leq \mref_{W_1}(O) + C ||\phi||_{Lip} \mathcal{B}_n((n+1)\Lambda^{-n})^{\eta_0} + C||\phi||_{Lip}\Lambda^{-2n} \mref_{W_2}(W_2) + C\mathcal{B}_n\Lambda^{-\alpha n}.
\end{align*}
Letting $n \rightarrow \infty$, all the error terms disappear. Outer regularity gives $\mref_{W_2}(HE) \leq \mref_{W_1}(E)$. Playing the argument with the curves reversed finishes the proof.
\end{proof}

\section{Global crossing and positivity}

We write $m_L$ for normalized Liouville measure on the essential
section $Y_0$ (equivalently, on $Y$ modulo a null set), and $m_W$ for
chart arclength on a curve $W$. The following results concern these
measures, not the reference measures $\mref_W$.

\begin{lemma}[{Short unstable manifolds; \rev{\cite{ChernovMarkarian2006}}}]
\label{lem:global-short-manifolds}
Let $M$ be the first-cap section of the ordinary stadium. There is a
constant $C>0$ such that for every stable curve $W\subset M$ and every
$\varepsilon>0$,
\begin{equation}\label{eq:global-opposite-radius}
 m_W\{x\in W:r_{\rm loc}^u(x)<\varepsilon\}\le C\varepsilon.
\end{equation}
\end{lemma}

\begin{corollary}[Opposite manifolds on the essential section]
\label{cor:global-opposite-manifolds}
For every genuine stable interval in $Y_0$, the local unstable radius is
positive at arclength-almost every point. Likewise, for every genuine
unstable interval in $Y_0$, the local stable radius is positive at
arclength-almost every point.
\end{corollary}
\begin{proof}
On the first-cap part this follows by letting $\varepsilon\rightarrow0$
in \rev{\eqref{eq:global-opposite-radius}}. On the last-cap part, decompose a
stable interval according to the regular finite inverse passages to the
preceding first-cap collision. Apply the lemma on each resulting stable
interval and transport back by the corresponding smooth branch, which
preserves arclength-null sets on compact regular subintervals. Exhaust
these branches by compact subintervals; the omitted cut points have zero
arclength. The physical and induced manifolds agree by \rev{\cite[\S5]{ChernovZhang2007}}.
Time reversal preserves $Y_0$ and exchanges the two types of manifolds,
giving the unstable-interval assertion.
\end{proof}

\subsection{Distortion and absolute continuity}

We use the following results for the essential return map $T$, in the notation for its singularity sets
$\widehat S_1$ and $\widehat S_{-1}$ used there.

\begin{lemma}[{Inverse distortion; \rev{\cite[Lemma~6.2]{ChernovZhang2007}}}]
\label{lem:global-inverse-distortion}
Let $V$ be an unstable interval avoiding $\widehat S_1$, and suppose
its backward iterates $T^{-j}V$ are smooth unstable intervals. There
exists a table-dependent constant $C_{\mathrm{dist}}\ge1$ such that, whenever the
indicated inverse iterates are defined,
\begin{equation}\label{eq:global-inverse-distortion}
 C_{\mathrm{dist}}^{-1}\le
 \frac{J_VT^{-n}(z)}{J_VT^{-n}(z')}
 \le C_{\mathrm{dist}}
 \qquad(z,z'\in V,\ n\ge0).
\end{equation}
\end{lemma}

\begin{proposition}[{Arclength holonomy; \rev{\cite[\S4.6]{ChernovZhang2005}}, \rev{\cite[Theorem~7.1]{ChernovZhang2007}}}]
\label{prop:global-arclength-holonomy}
Let $W_1,W_2$ be unstable intervals with uniformly bounded
first and second graph derivatives. Stable holonomy $H$ between the subsets joined by genuine stable segments is absolutely continuous with respect to arclength. If the connecting stable segments do not cross $\widehat S_{-1}$, its arclength Jacobian satisfies
\[
 C^{-1}\le JH\le C
\]
arclength-almost everywhere on its domain, for a uniform constant $C\ge1$. The analogous statement for unstable holonomy follows by time reversal (with the corresponding forward singularity restriction).
\end{proposition}

The measure $m_L$ is ergodic for $T$, since $T$ is induced from the ergodic collision map, and its unstable conditional measures are equivalent to arclength (see \rev{\cite[\S6]{ChernovZhang2007}}).

\begin{lemma} \label{lem:stable-crossings}
    Let $U\subset Y_0$ be a genuine open unstable interval and let $S\subset Y_0$ be a genuine open stable interval.  There is a smooth branch $T^n=F^N$, an interval $U_0\Subset U$, and an interior transverse intersection of $F^N U_0$ with $S$.  The intersection has positive buffers from both arc endpoints.  Both the essential time $n$ and the physical collision time $N$ are fixed on the branch.
\end{lemma}

\begin{proof}
    Shrink to compact intervals inside $U$ and $S$ and regular current charts. In particular place $U$ inside one current physical cell before applying the project's single-interval property. The arclength-almost-everywhere opposite-manifold conclusion above gives a compact set $K\Subset U$ of positive arclength and a number $d>0$ such that each point of $K$ has a stable arc of radius at least $2d$.  
    By restricting $K$ to a compact subset of positive arclength and decreasing $d$ if necessary, we may assume that the stable segments $W_d^s(u)$, $u\in K$, are contained in a common regular chart disjoint from $\widehat S_{-1}$. Moreover, by measurability of the stable manifolds and Lusin's theorem, we may assume, after a further restriction to a compact subset of positive arclength, that these segments vary continuously on $K$.
    Let
\[
       A=\bigcup_{u\in K}W^s_d(u).
\]
This is a measurable stable tube, and $m_L(A)>0$.  Indeed, its intersections with a small smooth family of unstable transversals are holonomy images of $K$. Absolute continuity in both directions makes those sections have positive arclength, and Fubini gives positive area.

We make a similar construction at the target interval $S$, using the other assertion of Corollary~\ref{cor:global-opposite-manifolds}. Choose a compact positive-arclength set $K^s\Subset S$ and $a>0$ such that, for every $z_*\in K^s$, the unstable interval
\[
 V_{z_*}=W^u_{4a}(z_*)
\]
exists. We restrict to a common regular first-return cell and choose $a$ small enough that all these intervals stay in that cell, hence avoid $\widehat S_1$. We also choose them inside one cap chart, with a fixed positive
margin in the horizontal domain of the graph representing $S$.
This is possible because $K^s$ lies in the interior of $S$ and
the graph slopes are bounded. We choose $a$ smaller still so that
the coordinate rectangles used below stay inside this chart. These choices follow by restricting
to a compact subset with uniform positive unstable radius and
uniform distance from the boundary of the cell. As above, we may
take the family to vary continuously on $K^s$. The reversed
absolute-continuity argument shows that
\[
 B=\bigcup_{z_*\in K^s}W^u_a(z_*)
 \qquad\text{satisfies}\qquad m_L(B)>0.
\]
Orient each $V_{z_*}$ by increasing horizontal coordinate and use
signed arclength $t$, with $t=0$ at $z_*$. Mark the two subintervals
\[
 V_{z_*}^-=\{-3a<t<-2a\},
 \qquad
 V_{z_*}^+=\{2a<t<3a\}.
\]
Each has length $a$, whereas $|V_{z_*}|=8a$. These subintervals
lie on opposite sides of $S$. Transversality on the chosen compact
family gives a positive distance between either subinterval and
$S$, bounded below by a fixed multiple of $a$. A sufficiently
small perturbation of a point in either subinterval therefore stays on the same side of $S$.

Let $C_{\mathrm{dist}}$ be the constant in Lemma~\ref{lem:global-inverse-distortion}, and fix $0<\eta<1/(32C_{\mathrm{dist}})$. The unstable conditional measures of $m_L$ are equivalent to arclength. One-dimensional Lebesgue differentiation on the unstable leaves therefore shows that almost every $y\in A$ is an arclength density point of $A$ on its unstable leaf. Select a measurable set $A_0\subset A$ with $m_L(A_0)>0$ and $r_0>0$ such that every $y\in A_0$ has an unstable interval of radius at least $r_0$ and
\begin{equation} \label{eq:global-uniform-density}
 m_{W^u(y)}\bigl(B^u_r(y)\setminus A\bigr)\leq 2\eta r
 \qquad (0<r<r_0).
\end{equation}
Here $B^u_r(y)$ is the unstable interval of radius $r$ about $y$. To obtain one common $r_0$, consider $A_q = A \cap \bigcup_{q\geq1}\{y \text{ : \eqref{eq:global-uniform-density} holds for} < 1/q\}$. By Lebesgue differentiation $m_L(A\setminus \bigcup_{q>0}A_q) = 0$ so there is some $q$ such that $A_q$ has positive measure. Then $A_0 = A_q$ can be chosen to be this set and $r_0=1/q$. 

Ergodicity implies that there are arbitrarily large integers $n$ with
\[
             m_L(A_0\cap T^{-n}B)>0.
\]
Choose such an $n$, and a regular point $y$ in this intersection. Write $z=T^n y\in W^u_a(z_*)$ for the corresponding $z_*\in K^s$, and let
\[
             I_n=T^{-n}V_{z_*} \quad I_n^{\pm} = T^{-n}V_{z_*}^\pm,
\]
The entire interval $I_n$ is a smooth genuine unstable interval containing $y$, because $V_{z_*}$ is a genuine past interval.  Uniform backward contraction gives $|I_n|\leq C\Lambda^{-n}8a$.  The distortion bound, Lemma \ref{lem:global-inverse-distortion}, gives
\begin{equation*}
    \frac{|I_n^\pm|}{|I_n|} \geq \frac{1}{C_{dist}} \frac{|V^\pm_{z_*}|}{|V_{z_*}|} = \frac{1}{8 C_{dist}}.
\end{equation*}
Moreover,
\begin{equation}\label{eq:global-window-size}
       |T^{-n}V_{z_*}^{\pm}|\geq\frac{|I_n|}{8C_{\mathrm{dist}}}.
\end{equation}
For large $n$, the unstable ball centred at $y$ with radius $|I_n|$ is defined and has radius below $r_0$.  It contains $I_n$.  Therefore equation \rev{\eqref{eq:global-uniform-density}} implies
\[
       m_{I_n}(I_n\setminus A)\leq2\eta|I_n|
                          <\frac{|I_n|}{8C_{\mathrm{dist}}}.
\]
By equation \rev{\eqref{eq:global-window-size}}, we can choose
\[
       y_+\in A\cap T^{-n}V_{z_*}^+ \quad y_-\in A\cap T^{-n}V_{z_*}^-.
\]
Let $u_\pm\in K$ be their stable projections to $U$.  Uniform  stable contraction gives
\[
       d(T^n u_\pm,T^n y_\pm)\leq C d\Lambda^{-n}.
\]
For sufficiently large $n$, $T^n u_-$ and $T^n u_+$ consequently remain on the two different sides of $S$, with a positive transverse buffer.

The passage from these two endpoints to a whole smooth image interval uses exact physical histories.  The interval $V_{z_*}$ has one complete physical past history, so $y_-$ and $y_+$ share the entire finite physical word from their initial positions to time $n$ of the essential map. Stable holonomy preserves that finite future word, so $u_-$ and $u_+$ share it as well.  The one-interval property for finite physical cells therefore puts the interval between $u_-$ and $u_+$ inside that same smooth branch.  Its image is an unstable graph joining the two sides of $S$, and must cross $S$ transversely.  The target chart geometry, the chosen windows, and $K^s\Subset S$ give positive endpoint  buffers.  The finite physical word fixes a collision time $N$ and proves the stated formulation for $F^N$. 
\end{proof}

\begin{remark}
    In the above proof, it would be natural to simply find one point in the intersection $A_0\cap T^{-n}B$ using ergodicity and by transversality, deduce the conclusion. This works when there are no singularities but the stable/unstable manifolds of the intersection point may be cut by a singularity curve before crossing $S$ and therefore we need two points in the same smooth branch to draw the conclusion.
\end{remark}

We have now done all the hard work ready to show that every unstable interval $U$ has positive mass with respect to the limit measures $\mref_U$.

\begin{lemma}
\label{lem:reference-positivity}
    Every nonempty open unstable interval $U$ has positive mass $\mref_U(U) > 0$.
\end{lemma}

\begin{proof}
    Choose an unstable interval $W_0$ with positive mass whose existence is given by Proposition \ref{prop:common-family}. By inner regularity and Proposition \rev{\ref{prop:positive-stable-radius}}, there is a compact positive mass $K_0\subset W_0$ such that every point have positive stable radius $r^s>c>0$ for some $c$ small. By potentially restricting $K_0$, using Lusin's theorem we may also assume the stable manifolds vary continuously on a positive $\mref_{W_0}$ measure compact set, still call this $K_0$. Choose $x \in \supp(\mref_{W_0}|_K)$. Then every open neighbourhood of $x$ contains positive mass with respect to $\mref_{W_0}|_K$.

    Apply Lemma \rev{\ref{lem:stable-crossings}} to $U$ and a small stable interval centred at $x$. A smooth image branch of $F^NU$ crosses this stable interval. Take an unstable ball $B_\epsilon(x)\cap K$ with small enough radius. Then for $\epsilon$ small enough, every point in this ball also has stable intersection with the smooth image of $U$. The ball has positive mass but the choice of $x$ and therefore stable holonomy pushes the positive mass onto the image of $F^NU$. Using conformality and equation \rev{\eqref{eq:conformal-final}} this retains positive mass on $U$.
\end{proof}

\section{Completion of the uniqueness proof}

We complete the proof of uniqueness by first showing that any MME conditioned on unstable intervals must agree with $\mref_W$ on almost every leaf. We then use a Hopf argument to conclude.  

\begin{proposition} \label{prop:reference-measures}
    Let $\nu$ be an induced MME on $Y$. Then for $\hat{\nu}$-almost every $C$
    \begin{equation} \label{eq:nu-c}
        \nu_C = \frac{\mref_C}{\mref_C(C)}.
    \end{equation}
\end{proposition}

\begin{proof}
    Write $M(C) = \mref_C(C) \in (0,\infty)$. Equation \rev{\eqref{eq:conformal-final}} and countably additivity gives a probability distribution
    \begin{equation*}
        q_C(A) = e^{-h\RR(A)}\frac{M(TA)}{M(C)} = \frac{\mref_C(A)}{M(C)}.
    \end{equation*}
    on any fixed return set $A\subset C$. By Proposition \rev{\ref{prop:relative-entropy}}
    \begin{equation*}
        \int D(\nu_C||q_C) = (h-h)\int \RR d\nu = 0.
    \end{equation*}
    Then $D(\nu_C||q_C) \geq 0$ for $\hat\nu$ almost every $C$ and for such $C$, $\nu_C=q_C$. 

    For $A \in \mathcal{A}^k \cap C$, use equation \rev{\eqref{eq:kl-actual}} to deduce $\hat\nu_C(A) = q_C(A)$ for all $k\geq1$. Since these $A$ generate the Borel sets then this proves equation \rev{\eqref{eq:nu-c}}.
\end{proof}

\begin{theorem}
    There is at most one MME for $F$.
\end{theorem}

\begin{proof}
    Let $\mu_1,\mu_2$ be ergodic MMEs for $F$ and let $\nu_i=(\mu_i)_Y$ be their respective induced probability measures for $T$. Fix a countable family of bounded Lipschitz functions on $Y$ which determine the Borel probability measures on Y. Let $B_i$ be the basin for $\nu_i$ on which the Birkhoff averages converge. Note $\nu_i(B_i)=1$. It is standard that the Basins are invariant under $T$ and that Birkhoff averages are constant on stable intervals.

    By Proposition \rev{\ref{prop:reference-measures}}, a $\nu_1$ typical unstable interval $W_0$ has conditional measure 
\[
\rev{\mref_{W_0}/\mref_{W_0}(W_0).}
\]
 Also, a $\nu_1$ typical unstable interval satisfies, $\mref_{W_0}(W_0\cap B_1)/\mref_{W_0}(W_0)=1$ and in particular $\mref_{W_0}(W_0\cap B_1)>0$. 
    Choose a compact $K \subset W_0\cap B_1$ with $\mref_{W_0}(K)>0$, such that every point in $K$ has stable intervals of a given size $c>0$. Again choose $x \in \supp(\mref_{W_0}|_K)$.

    Let $U$ be a $\nu_2$-typical unstable interval with $(\nu_2)_U(U \cap B_2)=1$. By Lemma \rev{\ref{lem:stable-crossings}}, there exists a subinterval $U_0 \Subset U$ and a smooth branch $V=T^nU_0$ (where $N=\RR_n(U_0))$ such that $V$ crosses a stable manifold centred at $x$. As in the proof of \rev{Lemma} \rev{\ref{lem:reference-positivity}}, there is compact set $K'$ around $x$ such that the stable interval through each point in $K'$ intersects $F^NU$ and $\mref_{W_0}(K')>0$. Using the holonomy property of $\mref_{W_0}$ we get a positive measure set $\mref_{F^NU}(HK')>0$. Pull this back to $U$ and use equation \rev{\eqref{eq:conformal-final}} to show that $\mref_{U}(f^{-N}(HK')) = e^{-hN}\mref_{F^NU}(HK')>0$. 

    Note that $F^{-N}(HK')$ is in the basin $B_1$. To see this, if $z \in F^{-N}(HK')$ then $T^Nz = Hx'$ for some $x'\in K'$. Then the $T^nz$ and $x'$ have the same Birkhoff averages and so $z \in B_1$. Then 
    \begin{equation}
        (\nu_2)_U(B_1) \geq (\nu_2)_U(F^{-N}(HK')) > 0.
    \end{equation}
    Since $(\nu_2)_U(B_2)=1$ then $(\nu_2)_U(B_1 \cap B_2)>0$. Thus $B_1 \cap B_2 \neq \emptyset$. Moreover $\nu_1=\nu_2$!

    We finish by using the identity
    \begin{equation*}
        \mu_i = \frac1{\int \RR d\nu_i} \sum_{j\geq0} (F^j)_*(\nu_i|_{\{\RR>j\}})
    \end{equation*}
    to show that $\mu_1=\mu_2$. Given this holds for any two ergodic MMEs then there must be exactly one MME.
\end{proof}

\begingroup
\ifmarkchanges\color{black}\fi

\endgroup

\end{document}